\documentclass{amsart}
\usepackage{bbm,amsaddr,hyperref}
\usepackage{amsmath,amsthm,amsfonts, amssymb,mathdots,enumitem,xcolor,mathtools}
\usepackage{float}
\usepackage{mathrsfs}
 \newtheorem{thm}{Theorem} [section]
 
 \newtheorem*{theorem*}{Theorem}
\newtheorem{definition}[thm]{Definition}
\newtheorem{lem}[thm]{Lemma}
 \newtheorem{prop}[thm]{Proposition}
\newtheorem{cor}[thm]{Corollary}

 \newtheorem*{prob*}{Problem}

\theoremstyle{remark}

\newcommand{\mP}{\mathcal{P}}  
 \newcommand{\mH}{\mathcal{H}} 
  \newcommand{\mG}{\mathcal{G}}
  
 \newcommand{\bP}{\mathbb{P}} 
 \newcommand{\bF}{\mathbb{F}}  
  \newcommand{\mL}{\mathcal{L}}
\newcommand{\ep}{\epsilon}
\newcommand{\wt}{\mathrm{wt}}
\newcommand{\GL}{\mathrm{GL}}
\newcommand{\PGL}{\mathrm{PGL}}

\newcommand{\Spec}{\mathrm{Spec'}}
\newcommand{\Span}{\mathrm{Span}}
\newcommand{\Rad}{\mathrm{Rad}}

\newcommand{\bbbm}{ \begin{bmatrix}} \newcommand{\bebm}{\end{bmatrix}}
\newcommand{\bbm}{ \begin{pmatrix}} \newcommand{\bem}{\end{pmatrix}}
\newcommand{\bbsm}{ \left( \begin{smallmatrix}} \newcommand{\besm}{\end{smallmatrix} \right)}
\newcommand{\beq}{\begin{equation}}      \newcommand{\eeq}{\end{equation}}
\newcommand{\beqn}{\begin{eqnarray}}      \newcommand{\eeqn}{\end{eqnarray}}
\newcommand{\beqs}{\begin{eqnarray*}}      \newcommand{\eeqs}{\end{eqnarray*}}
\newcommand{\bep}{\begin{proof}}      \newcommand{\eep}{\end{proof}}

\def\bF{\mathbb F}
\def\bP{\mathbb P}

\newcommand{\D}{\mathrm{dim}}
 \newcommand{\stirling}[2]{\genfrac{[}{]}{0pt}{1}{#1}{#2}}
 \newcommand{\Stirling}[2]{\genfrac{[}{]}{0pt}{0}{#1}{#2}}

\begin{document}
\title{Higher weights of Line Polar Grassmann Codes of Orthogonal type}
\author{Krishna Kaipa$^1$, Somi Gupta$^2$}
\address{$^1$Department of Mathematics, Indian Institute of Science Education and Research, Pune, Maharashtra, 411008, India.}
\address{$^2$College of Sciences,
UAE University, Al Ain, 15551, UAE.}
\email{$^1$kaipa@iiserpune.ac.in,  $^2$somi.gupta@uaeu.ac.ae}
\date{}

\begin{abstract}
Let $(V, \eta)$ be a vector space over a finite field of odd characteristic, equipped with a non-degenerate quadratic form $\eta$ of Witt index $n$. The form is hyperbolic, parabolic or elliptic according as $e= \text{dim}(V)-2n$ is $0, 1$ or $2$. Polar Grassmann codes of orthogonal type arise from the projective system given by the points of the Pl\"{u}cker embedding of the Grassmannian of $k$-dimensional isotropic subspaces of $V$. The metric properties of these codes are hard to determine, and even the minimum distance has not been determined, except in the parabolic case for  $k=2$ for all $n$, and also $(k,n)=(3,3)$. In this work, we determine the minimum distance, second minimum weight, as well as the first $(n+e-1)$ higher weights for the case $k=2$ and each $e \in \{0,1,2\}$. 
\end{abstract}
 \maketitle
\section{Introduction}
\label{introduction}
Let $(V, \eta)$  denote a vector space over a finite field  $\bF_q$ of odd characteristic, equipped with a non-degenerate quadratic form $\eta$ of  Witt index $n$. The quadratic form $\eta$ is of hyperbolic, parabolic, or elliptic type according as $e=\text{dim}(V)-2n$ equals $0,1$ or $2$, respectively. A vector $u \in V$  is called isotropic if $\eta(u)=0$, and a subspace $W\subset V$ is called isotropic if every vector in $W$ is isotropic. For each $1\leq k\leq n$, the orthogonal Grassmannian $X_k(V)$ is the set of all $k$-dimensional isotropic subspaces of $V$. The code $C_k(V)$ is associated to the projective system defined by the Pl\"{u}cker embedding of $X_k(V)$ into $\bP( \wedge^k V)$. When this embedding  is non-degenerate, 
the code $C_k(V)$ can be obtained by puncturing the Grassmann codes  (associated to the projective system given by the Pl\"{u}cker embedding of the Grassmannian of all $k$-dimensional subspaces of $V$) 
by puncturing on the coordinates which correspond to non-isotropic subspaces of $V$.  Grassmann codes have been widely studied from the point of view of their weight spectrum, higher weights, and automorphism groups. See, for example, \cite{Ryan1}, \cite{Nogin1}, \cite{Nogin2}, \cite{GL}, \cite{GPP}, \cite{GhorpadeKaipa}, and \cite{KP}.\\

The codes $C_k(V)$ associated to the orthogonal Grassmannian $X_k(V)$ were introduced in \cite{CG1} and further studied in \cite{CG2}, and \cite{Ilaria3}. The basic open problem concerning these codes is to determine their minimum distance. When $e=1$, the minimum distance of $C_2(V)$ was determined for even $q$ in \cite{CG2} and for odd $q$ in \cite{Ilaria3}. In \cite{CG2}, Cardinali and Giuzzi determined the second minimum weight of $C_2(V)$ for even $q$ and $n\neq3$. For $n\geq3$ and odd $q$, they conjectured the second minimum weight of $C_2(V)$.  %Furthermore, for $n=3$ and odd $q$, they conjectured the second minimum weight of $C_2(V)$. 
We prove their conjecture for $n>3$, and disprove it for $n=3$  (see \S \ref{e=1}). The minimum distance of $C_3(V)$ for $k=3$ and $e=1$ was determined in \cite{CG1}. The authors also gave a lower bound on the minimum distance of $C_k(V)$, for $1\leq k\leq n$, and the weight spectrum for $C_2(V)$ for $n=2$. In this paper, for odd $q$ and $e \in \{0,1,2\}$, we determine
(i) the minimum distance, (ii) the second minimum weight, and (iii) the first $(n+e-1)$ higher weights of the code $C_2(V)$. We now state our results in more detail.

\subsection{Statement of results}
  To state our results, we introduce some notation. Further details are given in Section \ref{Prelim}. We write $(V, \eta)=V(n,e)$ to indicate that  $n$ is the Witt index of $(V, \eta)$ and 
$e=\text{dim}(V) -2n$. Recall that $\eta$ is hyperbolic, parabolic, or elliptic according as $e=0,1$ or $2$.
A \emph{standard basis} of $V=V(n,e)$ is a basis $b_1, \dots, b_{2n+e}$ with respect to which the quadratic form $\eta$ on $V$ is given by:
\[ \eta( \sum x_i b_i)=\sum_{i=1}^n x_{2i-1}x_{2i} + \begin{cases} 0 & \text{ if $e=0$ (hyperbolic case)}\\
x_{2n+1}^2, \ep x_{2n+1}^2 & \text{ if $e=1$ (parabolic case)}\\
x_{2n+1}^2 - \ep x_{2n+2}^2 & \text{ if $e=2$ (elliptic case).}
\end{cases} \]
Here $\ep$ is a fixed non-square in $\bF_q$. A quadratic space is called \emph{anisotropic} if it has no non-zero isotropic vectors. Every anisotropic quadratic space $(V, \eta)$ is isomorphic to $V(0,e)$, which we denote by $[e]$ for short. (More precisely, when $e=1$, there are two isometry classes of anisotropic quadratic spaces, represented by $[1]$ and $[1^\ep]$, which are $\bF_q$ with quadratic forms $\eta(x)=x^2$ and $\eta(x)=\ep x^2$, respectively.)  The quadric $X_1(V)$ in $\bP(V)$ consists of one-dimensional isotropic subspaces of $V$ gives the code $C_1(V)$ of dimension $\dim(V)=2n+e$ and length 
\[ |X_1(V)| =(q^n-1)(q^{n+e-1}+1)/(q-1).\] The code $C_1(V)$  is well understood.  In particular, it is straightforward to determine not only the  weight enumerator polynomial of $C_1(V)$ but also the $r$-th higher weight enumerator polynomial for each $r$ (see \S \ref{sec_C_1}).\\

In  Lemma \ref{non_degenerate}, we show that the Pl\"ucker embedding of the isotropic Grassmannian $X_2(V)$ into 
$\bP(\wedge^2 V)$ is non-degenerate.  Hence this projective system defines the code $C_2(V)$ of dimension $\binom{2n+e}{2}$ and length $|X_2(V)|$ (see \S \ref{sec_C_2}).
The codewords of $C_2(V)$ can be thought of as elements of $\wedge^2  V^*$, i.e., alternating $2$-forms on $V$. The radical of a codeword $\varphi \in \wedge^2 V^*$ is Rad$(\varphi)=\{u \in V \colon \varphi(u, V)=0\}$ . The rank of $\varphi$ number defined as  $(\dim(V)-\dim\Rad(\varphi))$ is always an even integer $2r$. We say $\varphi$ is decomposable if its rank is $2$.  The bilinear form $\mathcal B: V \times V \to \bF_q$ associated with $\eta$ induces an isomorphism $\sharp:V^* \to V$ defined by $\mathcal B(f^\sharp, v)=f(v)$ for $f \in V^*$. We also use $\sharp$ to denote induced isomorphism $\sharp: \wedge^2 V^* \to \wedge^2 V$. For a decomposable codeword $\varphi$,  the element  $\varphi^\sharp$ in $\bP(\wedge^2 V)$  is the Pl\"ucker image of a $2$-dimensional subspace $U_\varphi$ of $V$. We classify a decomposable codeword $\varphi$, according to the restriction of $\eta$ to $U_\varphi$. Specifically, we call $\varphi$
\begin{enumerate} [label=(\roman*)]
    \item \emph{hyperbolic},  if $(U_{\varphi}, \eta|_{U_\varphi})$ is a  hyperbolic plane
    \item \emph{elliptic}, if $(U_{\varphi}, \eta|_{U_\varphi}) \simeq [2]$
    \item \emph{isotropic}, if $\eta|_{U_\varphi}$ is zero
    \item $1$-decomposable, if $\text{dim}( \text{Rad}(\eta|_{U_\varphi}))=1$ (and $U_\varphi/\text{Rad}(\eta|_{U_\varphi}) \simeq [1]$ or $[1^\ep]$).  To distinguish the cases $U_\varphi/\text{Rad}(\eta|_{U_\varphi}) \simeq [1]$ and  $[1^\ep]$, we use the notation $[1]$-decomposable and $[1^\ep]$-decomposable, respectively.
\end{enumerate}
    For $V=V(n,e)$, it is also convenient to call that $\varphi$ is \emph{$e$-decomposable} if
    the restriction of $\eta$ to $U_{\varphi}$  has a $(2-e)$-dimensional radical and $U_{\varphi}/\Rad(\eta|_{U_\varphi}) \simeq [e]$. We note that $\varphi$ being $e$-decomposable is the same as $\varphi$ being isotropic, $1$-decomposable or elliptic, according as $e=0, 1$ or $2$.\\

We say that the form $\varphi \in \wedge^2 V^*$ is $\eta$-\emph{symplectic}, if there is a standard basis $b_1, \dots, b_{2n+e}$ of $V$ and $c\in\bF_q$, with respect to which 
\begin{equation*}
\varphi^\sharp=\begin{cases}
\lambda (\sum_{i=1}^n b_{2i-1}\wedge b_{2i}) & \text{ for   $e \in\{0, 1\}$}\\
\lambda (\sum_{i=1}^n b_{2i-1}\wedge b_{2i}+ c \, b_{2n+1}\wedge b_{2n+2}) & \text{ for   $e=2$},
\end{cases}
\end{equation*}
for some $\lambda \in \bF_q^\times$ and $c \in \bF_q$ (see Definition \ref{symplectic} for a coordinate free definition). We are now ready to state our results:
 % Let $b^1, \dots, b^{2n+e}$ denote the  dual basis of $V^*$ corresponding to a  standard basis $b_1, \dots, b_{2n+e}$ of $V$.   Let $\mG = \bP \mathrm{GO}(V)$, where $\mathrm{GO}(V)$ is the subgroup of $\mathrm{GL}(V)$ consisting of elements which preserve $\eta$ up to a scalar multiple. For $\varphi\in \bP(\wedge^2 V^*)$, the weight $\wt(\varphi)$ only depends on its $\mG$ orbit, and hence we use the notation $\wt(\mG \cdot \varphi)$ for a $\mG$-orbit $\mG \cdot \varphi$.  Given a non-zero decomposable form $\varphi \in \wedge^2 V^*$, let $U_\varphi$ be the $2$-dimensional subspace of $V$, such that $U_\varphi^\flat$ is represented by $\varphi$. Based on the quadratic form $\eta|_{U_\varphi}$, we say     The length $N$ of the line polar Grassmann code $C_2(V)$ is  the cardinality of $X_2(V)$ which is \[N=\tfrac{(q^n-1)(q^{n-1}-1)(q^{n+e-1}+1)(q^{n+e-2}+1)}{(q-1)(q^2-1)}.\] Viewing $X_2(V)$ as the lines of the quadric $X_1(V)$, the cardinality of $X_2(V)$ equals the expression $N(m;n,w)$ of  \cite[Theorem 1.41(i)]{Hirschfeld4} with $(m,n,w)=(1, 2n+e-1, 2-e)$. The dimension of the code $C_2(V)$ is $K=\binom{2n+e}{2}$ (see  Lemma \ref{non_degenerate}).  The minimum distance, and the  second minimum weight of the codes $C_2(V)$, as well as the codewords realizing these weights,  are given in the next two theorems:
\begin{thm}\label{min_dist}
Let $d(C)$ denote the minimum distance of the  code $C=C_2(V(n,e))$, 
\begin{enumerate}
   \item   For $n \geq 4-e$,
\[ d(C)= q^{(4n-7 +2e)}\, \prod_{i=1}^e(1-q^{-(n-2+i)})=\begin{cases}
       q^{4n-7} &\text{ if $e=0$}\\
       q^{4n-5}-q^{3n-4} &\text{ if $e=1$}\\
       q^{4n-3}-q^{3n-2}-q^{3n-3}+q^{2n-2} &\text{ if $e=2$}
   \end{cases}\]  
   and is attained only for $e$-decomposable codewords.\\
   \item  for $n <4-e$, i.e. $(n,e) \in \{ (2,0), (3,0), (2,1)\}$, we have:
   
   \begin{enumerate} [label=(\roman*)]
   \item $d(C)=(q-1)$ when $(n,e)=(2,0)$, and is attained only for $\eta$-symplectic codewords.
   \item $d(C)=(q^5-q^2)$ when $(n,e)=(3,0)$, and is attained only for $\eta$-symplectic codewords.
   \item  $d(C)=q^{(4n-7 +2e)}\, \prod_{i=0}^{e-1}(1-q^{-(n-1+i)})=(q^3-q^2)$ as in part (1) when $(n,e)=(2,1)$,  but is also attained by $\eta$-symplectic codewords.\\
\end{enumerate}
\end{enumerate}
\end{thm}
\begin{thm}\label{second_min_wt}
Let $d'(C)$ denote the second minimum weight of the  code $C=C_2(V(n,e))$ 
\begin{enumerate}
 \item For $e=0$ 
\begin{enumerate} [label=(\roman*)]
\item  $d'(C)=q^{4n-7}(1+q^{-(n-2)})(1-q^{-(n-1)})$ when $n \geq 4$ and   is attained
\begin{enumerate} [label=(\alph*)]
   \item  only for    decomposable hyperbolic codewords   when $n>4$,
  \item and additionally, also for $\eta$-symplectic codewords,  when $n=4$.\\
    \end{enumerate}
    \item  $d'(C)=q^{4n-7}$ when $n \in \{2,3\}$ and is attained only for $e$-decomposable  codewords.\\
\end{enumerate}
\item  For  $e=2$, we have  
$d'(C)=(q^{4n-3}-q^{3n-2})$ 
\begin{enumerate}[label=(\roman*)]
       \item and is attained only for  $1$-decomposable codewords  when $n\geq3$,
   \item If $n=2$, the second minimum distance is realized by three types of codewords: (a)  $1$-decomposable  codewords, (b)   $\eta$-symplectic codewords, and (c) codewords $\varphi$ for which Rad$(\varphi)=\ker(T_\varphi)$ is a $2$-dimensional isotropic subspace of $V$ and  $T_\varphi^2(V)=\ker(T_\varphi)$. \\
\end{enumerate}
\item For $e=1$ 
\begin{enumerate} [label=(\roman*)]  \item  $d'(C)=(q^{4n-5}- q^{2n-3})$, when $n \geq 4$, and it is attained only for 
decomposable codewords which are hyperbolic or elliptic (see also \cite[Remark 3.10]{CG2}).
\item  $d'(C)=(q^7-q^4)$, when $n=3$,  and is attained only for $\eta$-symplectic codewords.
\item $d'(C)=(q^3-q)$, when $n=2$ (see \cite[Theorem 2.4]{CG1}).\\
\end{enumerate} 

\end{enumerate}

\end{thm}

% The first $(n+e-1)$ generalized higher weights of the code $C_2(V(n,e))$ are given in the next theorem: 
% Since we give classification of the second minimum weight codewords of $C_2(n;[e])$, the natural question leads us to computing the higher weights. We established $n+e-1$ generalized higher weights of the codes $C_2(n;[e]).$ We further summarize our result here. 
\begin{thm}\label{higher_wt}
For $C=C_2(V(n,e))$ the first $(n+e-1)$ generalized higher weights $d_r(C)$ are:
\begin{enumerate}
    \item For  $e=1$,   \[ d_r(C)=(q^{3n-4}+q^{3n-5} + \dots +q^{3n-3-r}) (q^{n-1}-1), \quad 1 \leq r \leq n.\]

    \item For $e=2$,
    \[ d_r(C)=(q^{n}+q^{n-1} + \dots +q^{n+1-r}-1) (q^{n-1}-1)q^{2n-2}, \quad 1 \leq r \leq n+1.\]

    \item For  $e=0$ and 
   \begin{enumerate}[label=(\roman*)]
        \item  $n \geq 4$,
        \[ d_r(C)=(q^{4n-7}+q^{4n-8} + \dots +q^{4n-r-6}), \quad 1 \leq r \leq n-1.\]

        \item   $n=3$,  $d_1(C)=(q^5-q^2)$ and
        $d_2(C)=(q^5+q^4-q^2)$. %The latter is realized by the pencil
       % $\{ (b^1 \wedge (b^2+x b^3)+ b^3 \wedge (b^4-x b^1) +b^5 \wedge b^6) \colon x \in \bF_q \cup \infty\}$, where the point at $x=\infty$ is 
       % $b^1 \wedge b^3$.

        \item  $n=2$, then $d_{n+e-1}=d_1$ is just the minimum distance $(q-1)$.
\end{enumerate}
\end{enumerate}
\end{thm}
This paper is organized as follows. In Section \ref{Prelim}, we discuss the preliminaries and fix our notation. We also determine the weight spectrum and the $r$-th higher weight enumerator of $C_1(V)$.
 In Section \ref{dec-symplectic}, we compute the weights of decomposable and $\eta$-symplectic codewords in $C_2(V)$. In Section \ref{minimum}, we determine the minimum distance and the second minimum weight of the codes $C_2(V(n,e))$. Finally, in Section \ref{higher},  we  determine the first $(n+e-1)$ higher weights of the codes $C_2(V(n,e))$.

\section{Preliminaries} \label{Prelim}
\subsection{Quadratic Spaces} A quadratic form  $\eta:V \to \bF_q$ on a 
finite dimensional vector space $V$ over $\bF_q$ (with $q$ odd) is the function $\eta(v)= \mathcal{B}(v,v)/2$, where $\mathcal{B}: V \times V \to \bF_q$ is a  bilinear form on $V$. The radical of  the quadratic form $\eta$, denoted $\text{Rad}(\eta)$  is the kernel of the linear map 
\beq \label{eq:flat}
\flat: V \to V^*, \quad v^\flat = \mathcal B(v,-). \eeq
We say $\eta$ is non-degenerate if Rad$(\eta)=\{0_V\}$.  In this case, we denote the inverse map by $\sharp:V^* \to V$, given by $\mathcal{B}(f^\sharp,u)=f(u)$.

% is a function satisfying (i) $\eta(c v)=c^2 \eta(v)$ for all $c \in \bF_q$, and (ii) there exists a bilinear form  such that $\eta(u+v)-\eta(u) -\eta(v)=B(u,v)$ for all $u,v \in V$. For any $v \in V$, the functional on $V$ (i.e., element of the dual space $V^*$) defined by $u \mapsto B(v,u)$ will be denoted as $v^\flat$. We say $\eta$ is a \emph{non-degenerate quadratic form} if the linear map $\flat:V \to V^*$ is an isomorphism. 
 We say  $(V, \eta)$ is a \emph{quadratic space} if $\eta$ is a non-degenerate quadratic form on $V$. Two quadratic spaces $(V,\eta)$ and $(V',\eta')$ are called isometric if there is a linear isomorphism $h:V \to V'$ such that $\eta'(h(v))=\eta(v)$, for all $v \in V$. A vector $v \in V$ is called isotropic or isotropic if $\eta(v)=0$. A linear subspace $W$ of $V$ is called an isotropic subspace if every vector $w \in W$ is isotropic. 
The quadratic space $(V, \eta)$ is called anisotropic if there is no nonzero isotropic vector in $V$. There are exactly four types of anisotropic quadratic spaces, up to isometry, which we denote as
\begin{enumerate}
    \item $[0]$ is the trivial vector space with the zero quadratic form,
\item $[1]$ and $[1^\ep]$ are the quadratic spaces $\bF_q$ with  $\eta(x)=x^2$ and $\eta(x)=\ep x^2$ respectively.
\item  $[2]$ is $\bF_{q^2}$ (regarded as a $2$-dimensional vector space over $\bF_q$) with  $\eta(x)=\text{Norm}_{\bF_{q^2}/\bF_q}(x)$. 
\end{enumerate}
A \emph{hyperbolic plane} $\mathcal H$ is a quadratic space isometric to the quadratic space $\bF_q^2$ with quadratic form $\eta(x,y)=xy$. The \emph{Witt index} $n$ of a quadratic space $(V,\eta)$  is the maximum possible dimension of an isotropic subspace of $V$. It is well known (see \cite[p.106, Theorem 5.2.4]{Hirschfeld_book})  that any quadratic space $(V,\eta)$ is isometric to 
 the orthogonal direct sum of $n$ hyperbolic planes and an anisotropic space.  From the classification of anisotropic spaces mentioned above, it follows that  $V$ is isometric to
\beq\label{eq: V_n_e} V(n,e) = (\oplus_\perp^n \mathcal H)  \oplus_\perp [e] \eeq 
for some  $[e] \in \{ [0], [1], [1^\ep], [2]\}$.
By a \textit{standard basis}  $b_1, \dots, b_{2n+e}$
 of $V(n,e)$ we mean a basis with respect to which  
\beq  \label{eq:eta_canonical_form} \eta( \sum x_i b_i)=\sum_{i=1}^n x_{2i-1}x_{2i} + \begin{cases} 0 & \text{ if $[e]=[0]$ (hyperbolic case)}\\
x_{2n+1}^2, \ep x_{2n+1}^2 & \text{ if $[e]=[1], [1^\ep]$ (parabolic case)}\\
x_{2n+1}^2 - \ep x_{2n+2}^2 & \text{ if $[e]=[2]$ (elliptic case).}
\end{cases} \eeq

The cardinality of the quadric  $X_1(V)$ is  (see \cite[p.16]{Hirschfeld4})
\begin{equation}
    |X_1(V)|=(q^n-1)(q^{n+e-1}+1)/(q-1).
\end{equation}
We define $\hat{X}_1(V)$ to be the lift of $X_1(V)$ to $V\setminus \{0\}$, or in other words $\hat{X}_1(V)=\{v \in V \colon  \eta(v)=0\}$. Clearly, $|\hat{X}_1(V)|=(q-1)|X_1(V)|$. More generally, the cardinality of the isotropic Grassmannian $X_k(V)$ is 
\begin{equation} \label{eq:X_k}
    |X_k(V)|=\Stirling{n}{k}_q \, \prod_{i=1}^k (1+q^{n+e-i}),
\end{equation}
where $\stirling{n}{k}_q = \prod_{i=1}^k \tfrac{(q^{n+1-i} -1)}{(q^i-1)}$.  
 \subsubsection*{Isometry group} Given a quadratic space $(V, \eta)$, an isometry of $V$ is an element $g \in \GL(V)$ satisfying $\eta(g v)= \eta(v)$ for all $v \in V$. The orthogonal group $O(V)$ is the subgroup of the general linear group $\GL(V)$ consisting of all isometries of $V$. We will make frequent use of \emph{Witt's extension theorem} \cite[p.41, Theorem 5.2]{Grove} which states that if there is an isometry $h: V_1 \to V_2$ between two subspaces $V_1, V_2$ of a quadratic space $(V, \eta)$ then there exists an element $g \in O(V)$ such that $g$ restricts to $h$ on $V_1$. We will use the notation $V_1 \simeq V_2$ to say that there exists an isometry between $V_1$ and $V_2$, equipped with their restricted quadratic forms.  At the projective level,  it is more useful to work with the group $\mG(V):= \mathrm{PGO}(V)$. Here, the group $\mathrm{GO}(V)$ is the subgroup of the general linear group $\GL(V)$ consisting of all similitudes of $(V,\eta)$, i.e. those $g \in \GL(V)$ such that $\eta(g v) = \lambda \eta(v)$ for some $\lambda \in \bF_q^\times$ and for all $v\in V$. The group $\mathrm{PGO}(V)=\mathrm{GO}(V)/F^\times \subset \PGL(V)$,  where $F^\times$ is the group of scalar matrices in $\GL(V)$. The sizes of these groups for $n\geq1$ are (see \cite[Theorem 9.11]{Grove} and \cite[Theorem 1.44]{Hirschfeld4})
\begin{align}
  \nonumber  |\mG(V(n,0))|&=|O(V(n,0))|=2 q^{n(n-1)} (q^n-1) \prod_{i=1}^{n-1}(q^{2i}-1)\\
    |\mG(V(n,2))|&=|O(V(n,2))|=2 q^{n(n+1)} (q^{n+1}+1) \prod_{i=1}^{n}(q^{2i}-1)\\
  \nonumber  |\mG(V(n,1))|&=\tfrac{1}{2} |O(V(n,1))|= q^{n^2}  \prod_{i=1}^{n}(q^{2i}-1).
\end{align}
Here $\mG(V(n,[1^{\ep}]))$ and $\mG(V(n,[1]))$ have the same size which we have denoted $\mG(V(n,1))$.

\subsubsection*{Degenerate quadratic forms} For vector spaces $V_1$ and $V_2$ equipped with possibly degenerate quadratic forms $\eta_1$ and $\eta_2$ respectively, the \emph{orthogonal direct sum} $V_1 \oplus_\perp V_2$ is the vector space $V_1 \oplus V_2$ equipped with the quadratic form \[\eta(v_1,v_2)=\eta_1(v_1) + \eta_2(v_2).\] For example, $V(n,e)  = V(n,0) \oplus_\perp [e]$ and $V(n,0) = V(1,0) \oplus_\perp \dots \oplus_\perp V(1,0)$. The vector space $\bF_q^m$ with the zero quadratic form will be denoted just as $\bF_q^m$. As before,  let Rad$(\eta)$ be the kernel of the linear map $\flat: V \to V^*$ defined by $v^\flat(u)=\mathcal{B}(v,u)$ where 
$\mathcal B$ is the bilinear form associated with $\eta$. It is easy to see that the function $\bar \eta(v +\Rad(\eta)) = \eta(v)$ is a well defined and non-degenerate quadratic form on the quotient space $V/\Rad(\eta)$, and hence the quadratic space $(V/\Rad(\eta), \bar \eta) \simeq V(m,e)$ for some integers $m, e$. Therefore, $(V, \eta) \simeq V(m,e) \oplus_\perp \Rad(\eta)$.

 \subsection{The  generalized weights of a linear code \texorpdfstring{$C$}{} associated to a projective system}\hfill \\
We recall that the codewords of a code $C$ associated to a projective system $\mP \subset \bP(W)$ are elements of $W^*$, and the set of projective codewords is the space $\bP(W^*)$ or the hyperplanes of $W$ (see \cite{Nogin1}, \S 1 and \S5). The weight of a codeword corresponding to a hyperplane $\mH$ is just $|\mP \setminus \mH |$ (counted with multiplicity in case $\mP$ is a multiset), and $r$-dimensional subcodes $C_r \subset C$ correspond to linear subspaces of codimension $r$ of $W$. If $L_r$ is a codimension $r$ linear subspace of $\bP(W^*)$ corresponding to $C_r$, then the weight of $C_r$ is just $|\mP \setminus L_r|$. We recall that the weight of the subcode $C_r$ (see \cite{Wei})  is defined to be 
\[ \#\{i  \colon  \exists (c_1, c_2,\dots,c_n)\in C_r \text{ such that } c_i\neq0\}.\]

%then  $ Any codeword of $c\in C(\Omega)$ can be seen as $c=a\cdot G$, where $a\in\bF_q^k$. It is straightforward to see that 
% \begin{equation}\label{w_codeword}
%     \wt(c)|\coloneqq |\Omega|-|\Omega\cap H_c|,
% \end{equation} where $H_c$ is hyperplane associated to the  equation $a \cdot x=0$, for $a\in\bF_q^k$. 
The $r$-th generalized weight of $C$ equals
\[d_r(C)= \min_{
L_r} |\mP \setminus L_r|,\]
where $L_r$ runs over all codimension $r$ linear subspaces of $\bP(W)$.
We recall (for example \cite[Corollary 1.1.70]{Tsfasman}) that the Griesmer bound on higher weights $d_r(C)$ of a linear code $C$ with minimum distance $d_1(C)$ asserts that 
% The quantity
% $$d_r=d_r(C)=\min\{\wt(D)|D\subseteq C, \dim(D)=r\}$$
% is called the $r$-higher weights of $C$. In particular, $d=d_1(C)$ is the classical Hamming weight or the minimum distance of $C$.
    \begin{equation} \label{eq:d_r} d_r\geq \sum_{i=0}^{r-1}\left\lceil \frac{d_1}{q^i}\right\rceil. \end{equation}
    % Further, we have that $0< d_1=d<d_2<\dots<d_k<n.$

    We also recall  (see  \cite[equation 1.1.3]{Tsfasman}) that for  a $r$-dimensional subcode $D$ of a linear code $C$ over $\bF_q$, the sum of the weights of all one-dimensional subcodes of $D$ equals $q^{r-1} \text{wt}(D)$:
\begin{equation} \label{eq:wt_subcode}
    \text{wt}(D)= \tfrac{1}{q^{r-1}} \sum_{ u \in \bP(D)} \text{wt}(u). 
\end{equation}
\begin{lem} \label{Griesmer_realize} For a linear code with minimum distance $d(C)$
\begin{enumerate}
    \item If there is a $r$-dimensional subcode $D$ of $C$ such that all the nonzero codewords of $D$ are minimum distance codewords, then
\[ d_r(C)=d(C) (1+1/q+ \dots +1/q^{r-1}).\]
\item If the locus of projective minimum distance codewords does not contain a line of $\bP(C)$, then 
    \[ d_r(C) \geq  d(C) +  d'(C)(1/q+ \dots + 1/q^{r-1}),\]
where $d'(C)$ is the second minimum weight of $C$.
\end{enumerate}
    
\end{lem}
\begin{proof}
(1): If all the nonzero codewords of $D$ are minimum distance codewords, then wt$(D)=d(C) (1+1/q+ \dots +1/q^{r-1})$ by \eqref{eq:wt_subcode}. It follows from the Griesmer-Wei bound that $d(C)$ must be divisible by $q^{r-1}$, and $d_r(C)=d(C) (1+1/q+ \dots +1/q^{r-1})$.\\

(2) Suppose the locus of minimum distance projective codewords does not contain a line of $\bP(C)$. Let $D$ be a $r$-dimensional subcode  of $C$. If no $c \in D$ is a minimum distance codeword, then by \eqref{eq:wt_subcode},  
\[ \text{wt}(D) \geq d'(C)(1+1/q + \dots+1/q^{r-1})  \geq  d(C) +  d'(C)(1/q+ \dots + 1/q^{r-1}).\]

Otherwise, we pick  $c \in D$ with wt$(c)=d(C)$, and let $\mL$ denote the family of  $(1+q+\dots+q^{r-2})$ lines of $\bP(D)$ through $c$. Thus 
\[ \bP(D) = \{c\} \coprod_{L \in \mL} (L \setminus \{c\}) \]
By hypothesis, $L$ contains at most $q$ elements (including $c$) of minimum distance, and hence the sum $\sum_{[u] \in L \setminus\{c\}} \text{wt}(u) \geq (q-1) d(C) +d'(C)$.
Using this in \eqref{eq:wt_subcode}, we get 
\[ \text{wt}(D) \geq  \frac{1}{q^{r-1}} [ d(C) + \sum_{L \in \mL} ((q-1) d(C)+ d'(C)) ] = d(C) +d'(C) (1/q+ \dots + 1/q^{r-1}) \]
\end{proof}

\subsection{Pl\"{u}cker Embedding of the Line orthogonal Grassmannian} \label{plucker_embedding} \hfill \\ Let $V = V(n,e)$ and let $G_2(V)$ denote the Grassmannian of $2$-dimensional subspaces of $V$ or, equivalently, the set of lines in $\bP(V)$. Recall the Pl\"{u}cker embedding $\imath: G_2(V) \hookrightarrow \bP(\wedge^2 V)$ maps a $2$-dimensional subspace $U$ of $V$ to $[u_1 \wedge u_2]$, where $\{u_1, u_2\}$ is a basis of $U$. This map is independent of the choice of basis of $U$ and realizes $G_2(V)$ as a projective variety in $\bP(\wedge^2 V)$ (cut out by the quadrics given by the Pl\"{u}cker relations, see for example \cite[\S 3.1]{Hirschfeld4}). Let $X_2(V)$ be the subset of $G_2(V)$ consisting of the isotropic subspaces $U$ of $V$. Equivalently it is the set of lines of $\bP(V)$ contained in the quadric $X_1(V)$. The following lemma shows that the projective system $\imath(X_2(V)) \subset  \bP(\wedge^2 V)$ is non-degenerate, i.e., it is not contained in any hyperplane of  $\bP(\wedge^2 V)$.
\begin{lem} \label{non_degenerate} Let $V=V(n,e)$ and consider the Pl\"{u}cker embedding $\imath:G_2(V) \to \bP(\wedge^2 V)$. The image $\imath(X_2(V))$ is not contained in any hyperplane of $\bP(\wedge^2 V)$.
\end{lem}
\begin{proof}
 Let $\bP(\mL)$ be the linear subspace of $\bP(\wedge^2 V)$ spaned by $\imath(X_2(V))$. Let $b_1, \dots, b_{2n+e}$ be a standard basis of $V$. Since $\{b_i\wedge b_j \colon 1\leq i<j\leq 2n+e\}$ forms a basis of $\mL$, it suffices to show that $b_i \wedge b_j \in \bP(\mL)$ for each such pair of indices.  We show that every decomposable element $\xi \in \bP(\wedge^2 V)$ lies in $\bP(\mL)$. Consider   $(U_\xi, \eta|_{U_\xi})$, where $U_\xi$ is the  $2$-dimensional subspace of $V$ represented by $\xi$. As  a quadratic space $(U_\xi, \eta|_{U_\xi})$ is of the five types (as mentioned in \S \ref{introduction}) namely, isotropic, $[1]$-decomposable, $[1^\ep]$-decomposable, hyperbolic, elliptic, consequently $\xi$ is $\mG(V)$-equivalent to 
 \begin{enumerate}
     \item $b_1 \wedge b_3$ 
     \item $(b_1 +b_2) \wedge b_3$
     \item  $(b_1 + \ep b_2) \wedge b_3$
     \item $b_1 \wedge b_2$  
     \item $ (b_1+b_2) \wedge (b_3-\ep b_4)$
 \end{enumerate}
 Observe that  $b_1 \wedge b_3, b_2 \wedge b_3, b_1 \wedge b_4, b_2 \wedge b_4$ represent elements of $X_2(V)$ and hence lie in $\mL$. Therefore,  it suffices to show that $b_1 \wedge b_2 \in \mL$. Since $X_2(V)$ and hence $\bP(\mL)$ is $\mG$-invariant, it suffices to show that $\mL$ contains a decomposable element $\xi  = u \wedge v$,  with $u, v$ spanning a hyperbolic plane (because by Witt's extension theorem $\xi \in \mG \cdot (b_1 \wedge b_2)$). Consider 
 \[ u=( (b_1+b_2)-(b_3-b_4))/2, \qquad v=  ( (b_1+b_2)+(b_3-b_4))/2.\]
 A direct computation shows that $\mathcal{B}(v,v)=0$ and $\mathcal{B}(u,v)=1$. Thus, $\xi$ represents  a hyperbolic plane
$\xi \in \mL$. However, we have already shown that each of the four decomposable terms in $\xi=b_1 \wedge b_3+b_2\wedge b_3 - b_1 \wedge b_4 -b_2\wedge b_4$ is in $
\mL$, and hence $\xi \in \bP(\mL)$.  This completes the proof that $\bP(\mL) =\bP(\wedge^2 V)$.
\end{proof}

 % Let $W$ be a vector space over $\bF_q$. Let $\Omega$ be a set of $n$ points spanning $\PG(k-1,q)$ in $\PG(W)$ such that there is a hyperplane $H$ of $\PG(k-1,q)$ with $\#(\Omega\setminus H)=d$ and for any hyperplane $H'$ $\#(\Omega\setminus H')\geq d$. Then, we say $\Omega$ is a $[n,k,d]_q$ projective system. Let $G$ be a matrix whose columns are the coordinates of representatives of points in $\Omega$. Then $G$ is a generator matrix for a $[n,k,d]_q$  linear code $C_{\Omega}$. If $C_{\Omega}$ is a non-degenerate linear code, then $\Omega$ is called a non-degenerate projective system. It is well known that there is a one-to-one correspondence between equivalence classes of non-degenerate $[n,k,d]_q$ projective systems and non-degenerate $[n,k,d]_q$  linear codes (see \cite{Nogin1}).

\subsection{Weight spectrum and higher weights of the code  \texorpdfstring{$C_1(V)$}{}} \label{sec_C_1} \hfill \\
It is easy to see that the quadric $X_1(V)$ is not contained in any hyperplane of $\bP(V)$. Let $C_1(V)$ denote the code of dimension $(2n+e)$ and length $(q^n-1)(q^{n+e-1}+1)/(q-1)$ associated with the projective system $X_1(V) \subset \bP(V)$.  The codewords of $C_1(V)$ are $v^\flat$ for $v \in V$. 
\begin{lem}\label{weightC_1} The weight of the codeword $v^\flat$ of $C_1(V)$ is given by:
     \[ \wt(v^\flat) = \begin{cases} q^{2n-2+e} &\text{ if $\eta(v)=0$} \\
q^{2n-2+e}+ (1-e) q^{n-1+\frac{e}{2}} &\text{ if $\eta(v) \neq 0$ and $e \in \{0,2\}$} \\
q^{2n-1}+q^{n-1}  &\text{ if $e=1$ and $\eta(v)$ is a non-square} \\
q^{2n-1}-q^{n-1}  &\text{ if $e=1$ and $\eta(v)$ is a non-zero square}.\end{cases}\]
\end{lem}
\begin{proof}
The case $e=1$ is proved in \cite[Lemma 3.1]{Ilaria3}. We now assume $e \in \{0,2\}$.  Clearly, $\wt(v^\flat) =| X_1(V) \setminus \bP(v^\perp)|$. If $\eta(v)=0$, then  $\Rad(\eta|_{v^\perp})= \bF_q \cdot v$ and  $v^\perp/ (\bF_q \cdot v) \simeq V(n-1,e)$. Therefore, 
\[ |\bP(v^\perp) \cap X_1(V)|= (1+ q |X_1(V(n-1,e))|),\]
and hence \[ | X_1(V) \setminus \bP(v^\perp) |=q^{2n-2-e}. \]
If $\eta(v) \neq 0$, then the fact that $(2n+e-1)$-dimensional space  $(v^\perp, \eta|_{v^\perp})$ is non-degenerate implies that it is a parabolic quadratic space of Witt index  $(n-1+e/2)$. Therefore, 
\[
|\bP(v^\perp) \cap X_1(V)|=(q^{2n-2+e}-1)/(q-1),\]
and hence \[ |X_1(V) \setminus \bP(v^\perp) |= q^{2n-2+e}+ (1-e) q^{n-1+\frac{e}{2}}.\]

% Lift the point $P$ to $v \in V$, the quantity  $-\eta(v) \in \bF_q^\times/(\bF_q^\times)^2$ is independent of the choice of the lift $P$. If $c\neq 0$, then it is equal to $c(\bF_q^\times)^2$. A non-zero $\rho\in V^*$ spans a one dimensional space $U$ spanned by $\rho^{\#}\in V$, which is either isotropic or anisotropic $(V(0,[1])) \text{ or }V(0,[1^{\ep}]))$.  Hence
% \[ 
% P^{\perp}\cap Q(n,[e]) \cong \begin{cases} 
% \text{cone with basis } Q(n-1,[e]) & \text{if } c=0 \\ 
% Q(n+\frac{e}{2}-1,[1])  & \text{if } c \neq 0\\
%  \end{cases} 
% \] 
% Using \eqref{w_codeword}, we have $\wt(\rho)=|Q(n,[e])|-|P^{\perp}\cap Q(n,[e])|$ as follows
% \begin{table}[H]
% \centering
%     \begin{tabular}{c|cc} 
%     $e$ & $c=0$ & $c\neq0$ \\\hline $[e]=[0]$ & $q^{2n-2}$ & $q^{2n-2}+q^{n-1}$ \\ $[e]=[2]$ & $q^{2n}$ & $q^{2n}-q^{n}$.\end{tabular}
% \end{table}

\end{proof}

\begin{cor}
    Let $C = C_1(V(n,e))$. The weight enumerator polynomial  $\text{W}_{C}(Z)= \sum_i A_i(C) Z^i$, where $A_i(C)$ is the number of weight $i$ codewords of $C$,  is given by
\begin{align*}
    1&+(q^n-1)Z^{q^{2n-2}}[ (q^{n-1}+1) + q^{n-1}(q-1) Z^{q^{n-1}}], \text{ for $e=0$}\\
1&+(q^{n+1}+1) Z^{(q^{2n}-q^{n})} \left[ q^{n}(q-1) +(q^n-1) Z^{q^{n}} \right],  \text{ for $e=2$}\\
1&+Z^{(q^{2n-1}-q^{n-1})}\left[ \tfrac{(q-1)q^n(q^n+1)}{2}+(q^{2n}-1)Z^{q^{n-1}}+\tfrac{(q-1)q^n(q^n-1)}{2}Z^{2q^{n-1}}\right],  \text{ for $e=1$}
\end{align*}

\end{cor}
\begin{proof}
For $e=0$ the minimum weight $q^{2n-2}$ is realized for the $(q^n-1)(q^{n-1}+1)$ isotropic codewords, and the remaining  $q^{n-1}(q^n-1)(q-1)$  anisotropic codewords have weight $(q^{2n-2}+q^{n-1})$. Similarly for $e=2$, the minimum weight $(q^{2n}-q^n)$ is realized for the $q^n(q^{n+1}+1)(q-1)$ anisotropic codewords, and the remaining $(q^n-1)(q^{n+1}+1)$ isotropic codewords have weight $q^{2n}$.  In the case $e=1$, there are three distinct weights of non-zero codewords, namely $(q^{2n-1}+q^{n-1}), q^{2n-1}$ and $(q^{2n-1} -q^{n-1})$ realized for codewords $v^\flat$ for which $\eta(v)$ is a non-square, non-zero square and zero, respectively. The number of such $v$ is easily seen to be $(q-1)q^n(q^n+1)/2$,  $(q^{2n}-1)$  and $(q-1)q^n(q^n-1)/2$  respectively.
\end{proof}

The $r$-th higher weight enumerator of a linear code $C$ is the polynomial \[ W^{(r)}_C(Z)=\sum_{i \geq 1} A_i(C)^{(r)} Z^i  = \sum_{D \leq C} Z^{\text{wt}(D)},\] where $D$ runs over all the $r$-dimensional subcodes of $C$, and $A_i(C)^{(r)}$ is the number of $r$-dimensional subcodes of $C$ of weight $i$. The $r$-th higher weight enumerator of the code $C_1(V)$ can be easily calculated using the formula \eqref{eq:wt_subcode}, which asserts that the weight of an $r$-dimensional subcode $D$ of $C$ equals $(1+q^{-1} +\dots+ q^{-(r-1)})$ times the average weight of a one-dimensional subcode of $D$. Since $D^\sharp$ is an $r$-dimensional subspace of $V$,  calculating wt$(D)$  boils down to determining for each $r$-dimensional subspace $U$ of $V$ \begin{itemize}
    \item  (if $e \in \{0,2\})$
     the number of non-zero isotropic vectors in $U$,
    \item (if $e=1$) 
    the  number of vectors $u \in U$ with $\eta(u)$ a non-zero square, and those with $\eta(u)$ a non-square in $\bF_q$.  
\end{itemize}
For simplicity, we restrict ourselves to the case $e=2$, and fully  determine the $W_C^{(r)}(Z)$ for $C = C_1(V)$ and $V\simeq V(n,2)$.  
Let $n_0(V), n_1(V)$ and $n_2(V)$ 
denote the number of $r$-dimensional subspaces $U$ of $V$, such that $U/\Rad(\eta|_U)$ is hyperbolic, parabolic, and elliptic respectively. 
 For $e' \in \{0,2\}$, we also decompose 
\begin{equation} \label{eq:n_0_n_2}
    n_{e'}(V) = \sum_{i=0}^{\lfloor (r-e')/2 \rfloor} n_{e',i}(V), \qquad e' \in \{0,2\},
\end{equation} 
where $n_{e',i}$ is the number of $r$-dimensional subspaces $U$ of $V$ such that $U/\Rad(\eta|_U )\simeq V(i,e')$. 
Using the formula 
\eqref{eq:wt_subcode},
\begin{align*}
     \text{wt}(U^{\flat}) &= \tfrac{1}{q^{r-1}} \left[ q^{2n} a_U + (q^{2n}-q^n) (1+q+\dots+q^{r-1}-a_U) \right]
     \\ &=(q^{2n}-q^n)(1+\tfrac{1}{q}+\dots+\tfrac{1}{q^{r-1}}) +q^{n-r+1} a_U,
\end{align*}  
where $a_U$ is the number of one-dimensional isotropic subspaces of $U$.   We have
\[ a_U = \begin{cases}
(1+q+\dots+q^{r-2} +q^{r-i-1}) &\text{ if $U/\Rad(\eta|_U )\simeq V(i,0)$}\\
(1+q+\dots+q^{r-2}-q^{r-i-2}) &\text{ if $U/\Rad(\eta|_U) \simeq V(i,2)$}\\
(1+q+\dots+q^{r-2}) &\text{ if $U/\Rad(\eta|_U)$ is parabolic}.
\end{cases}
\]
Therefore
\begin{align*}
W_C^{(r)}(Z) =Z^{d(C)(1+\frac{1}{q}+ \dots+\frac{1}{q^{r-1}}) } & \left[   \sum_{i=0}^{\lfloor r/2 \rfloor} n_{0,i}(V) Z^{q^{n-r+1}(1+q+\dots+q^{r-2} +q^{r-i-1})}  \right. \\
& \quad+ n_1(V) Z^{q^{n-r+1} (1+q+\dots+q^{r-2})} \\     & \quad + \left. \sum_{i=0}^{\lfloor r/2 \rfloor - 1} n_{2,i}(V) Z^{q^{n-r+1}(1+q+\dots+q^{r-2} - q^{r-i-2}) }  \right], 
\end{align*}
where $d(C)=(q^{2n}-q^n)$. The quantities $n_{0,i}(V), n_{2,i}(V)$and $n_1(V)$ are determined as follows. Clearly,
\begin{equation} \label{eq:n_1}
    n_1(V)= \stirling{2n+2}{r}_q - n_0(V)-n_2(V), \end{equation}
where the Gaussian binomial coefficient $\stirling{2n+2}{r}_q$
is just the number of $r$-dimensional linear subspaces of $V$, and the quantities $n_0(V)$ and $n_2(V)$ are determined in \eqref{eq:n_0_n_2}, in terms of the quantities $n_{0,i}(V)$ and $n_{2,i}(V)$. As for these last quantities, we refer to the quantity $N(m,t,v;n_V,w_V)$ from \cite[Theorem 1.57]{Hirschfeld4}, associated to
the quadratic space $(V, \eta) \simeq V(n,e)$. Here  $n_V=(\dim(V)-1)$ (and not  the Witt index $n$ of $V$), and $w_V = 2-e$. The  quantity  $N(m,t,v;n_V,w_V)$ is the number of $(m+1)$-dimensional subspaces of $U$ of $V$ satisfying \begin{enumerate}
     \item $\eta|_U$ has a radical of dimension $(m-t)$
    \item the $(t+1)$ dimensional quotient space $U/(\Rad(\eta|_U))$ is elliptic/parabolic/ hyperbolic according as  $v$ equals $0,1,2$ respectively.
\end{enumerate}
We can now determine the quantities $n_{0,i}(V)$ and $n_{2,i}(V)$:
\begin{align}  \label{eq:n_e_i}
\nonumber      n_{0,i}(V)&=N(r-1,2i-1,2;2n+1,0)\\
     n_{2,i}(V)&=N(r-1,2i+1,0;2n+1,0).
\end{align}

As an example, we illustrate with the case $r=n=2$. 
\[ W_C^{(2)}(Z) =Z^{(q^4-q^2)(1+\frac{1}{q})}  \left(  n_{0,0}(V) Z^{(q^2+q)}  
+ n_{0,1}(V) Z^{2q} + n_1(V) Z^{q}  +   n_{2,0}(V) \right).
\]
Either using \eqref{eq:n_e_i}, or directly, we get 
\[n_{0,0}(V)=(q^2+1)(q^3+1), \; n_{0,1}(V)=\tfrac{q^4(q+1)(q^3+1)}{2}, \; n_{2,0}(V)=\tfrac{q^4(q^2+1)(q^2-q+1)}{2}.\]
Next, using \eqref{eq:n_1}, we get $n_1(V)=q(1+q)(1+q^2)(1+q^3)$. Therefore,
\begin{align}
\nonumber W_C^{(2)}(Z) =(q^2-q+1) Z^{(q^4-q^2)(1+\frac{1}{q})} & \left[  (q^2+1)(q+1) Z^{(q^2+q)  }  
+ \tfrac{q^4(q+1)^2}{2} Z^{2q}  \right. \\
& \quad+\left. q(1+q)^2(1+q^2) Z^{q}  +   \tfrac{q^4(q^2+1)}{2}  \right].
\end{align}

\subsection{The Code \texorpdfstring{$C_2(V)$}{} and weight of its codewords using \texorpdfstring{$C_1(V)$}{}}\label{sec_C_2}  \hfill \\
By Lemma \ref{non_degenerate}, the embedding of $X_2(V)$ into  $\bP(\wedge^2 V)$ is non-degenerate and hence defines a projective system. The associated code is $C_2(V)$. More explicitly, a generator matrix for $C_2(V)$  is the matrix $G(C_2(V))$ of size $\binom{2n+e}{2} \times  |X_2(V)|$ whose columns are the Pl\"{u}cker coordinates of some representative of the points of $X_2(V)$. Since the embedding of $X_2(V)$ is non-degenerate, the matrix $G(C_2(V))$ has full row rank. Hence the dimension of $C_2(V)$ is $\binom{2n+e}{2}$. The length of $C_2(V)$ is equal to the cardinality of $X_2(V)$, i.e., the number of lines on the quadric $X_1(V)$. This number is given by 

\[|X_2(V)|=\tfrac{|X_1(V(n,e))| |X_1(V(n-1,e))|}{(q+1)}=\tfrac{(q^n-1)(q^{n-1}-1)(q^{n+e-1}+1)(q^{n+e-2}+1)}{(q-1)(q^2-1)}.\]

Changing of (i) a basis of $V$, (ii) the ordering of the points of $X_2(V)$, and (iii) vector representative of $\xi\in \bP(\wedge^2 V)$ yields a monomially equivalent codes.\\

We now derive a recursive relation for the weights of codewords in $C_2(V)$ following \cite[Section 2.2]{Ilaria3}. Let $\varphi\in\wedge^2V^*$ and $u \in V$ represents a point of $X_1(V(n,e))$. Set $V_u = u^\perp/ \bF_q u$. Since $u \in u^\perp$, Witt's decomposition theorem gives $V_u \simeq V(n-1,e)$. Recall that the interior multiplication operation $\imath_u \varphi\in V^*$ is defined by 
\[ \imath_u \varphi(v)= \varphi(u,v)  \text{ for all } u,v\in V.\]
For $v \in u^\perp$, the value of $(\imath_u \varphi)(v)$ depends only on the coset $v+\bF_q u$. Therefore, we get an element $\varphi_u \in V_u^*$ defined by 
\[\varphi_u(v +\bF_q u) = (\imath_u \varphi) (v) =  \varphi(u,v).\]

The space $(\wedge^2 V)^*$  of message words of $C_2(V)$  can be naturally identified with the space $\wedge^2 V^*$ of alternating $2$-forms  on $V$. Thus, the codewords of $C_2(V)$ can also be viewed as elements of $\wedge^2 V^*$. The \emph{radical} of $\varphi  \in \wedge^2 V^* $ is the subspace 
\[ \Rad(\varphi)=\{v \in V \colon \imath_u \varphi=0 \}.\]
Let $\sharp: V^* \to V$ be the linear map defined by $\mathcal{B}(\theta^\sharp,v) = \langle \theta, v \rangle$ for all $v \in V$.  
\begin{definition}
    For each codeword $\varphi$ in $C_2(V)$, we associate the  linear map  $T_{\varphi}:V\rightarrow V$ given by 
   
    \[T_{\varphi}(u)=(\imath_u\varphi)^{\sharp}.\]
\end{definition}

  The map $T_\varphi$ is the unique linear transformation of $V$ satisfying
  
\[\mathcal{B}(T_\varphi u,v)=\varphi(u,v)\qquad\text{for all }u,v\in V.\]

It follows immediately from the definition that $\Rad(\varphi)=\ker(T_{\varphi})$. We recall some properties of $T_{\varphi}$ from \cite[Section 3.1]{CG1}. 
 \begin{lem}\label{pro_Tvarphi}
 Let $\varphi\in\wedge^2V^*$, let $\lambda$ be a nonzero eigenvalue of $T_{\varphi}$ and $V_{\lambda}$ be the corresponding eigenspace. Then the following statement holds
 \begin{enumerate}
      \item for every $u\in\hat X_1(V)$, we have $\varphi_u\in V_u^*$ is the zero element if and only if $u$ is an eigenvector of $T_\varphi$. %Indeed $ \varphi_u(v) =B(T_\varphi u,v)=0$ for all $v \in u^\perp$ if and only if $T_\varphi u$ is a scalar multiple of $u$. 
      \item the image of $T_{\varphi}$ is contained in $\Rad(\varphi)^{\perp}$, moreover, Im$(T_{\varphi})=\Rad(\varphi)^{\perp}.$ 
\item the eigenspace $V_{\lambda}$ is totally isotropic with respect to $\varphi$.
\item if $\lambda$ is an eigenvalue of $T_{\varphi}$ then $-\lambda$ is also an eigenvalue of $T_{\varphi}$.
\item if $V_{\lambda}$ and $V_{\nu}$ are two eigenspaces of nonzero eigenvalues $\lambda\neq-\nu$ then $V_{\lambda}\oplus V_{\nu}$ is
totally isotropic.
 \end{enumerate}
     
 \end{lem}

  Let $\Spec(T)$ denote the set of nonzero eigenvalues of $T$.  By the preceding lemma, if $\lambda\in \Spec(T)$ then $-\lambda\in \Spec(T)$, we may therefore write
\[
\Spec(T)=\{\lambda_1,\dots,\lambda_l\}
\cup\{-\lambda_1,\dots,-\lambda_l\},
\] where $\lambda_i\neq\pm\lambda_j$ for $i\neq j$. Let 
\[X^+=\bigoplus_{i=1}^l V_{\lambda_i}\quad\quad X^-=\bigoplus_{i=1}^l V_{-\lambda_i}\] Since the eigenspaces occurring in each of the direct sums defining $X^+$ and $X^-$ are totally isotropic, both $X^+$ and $X^-$ are totally isotropic subspaces of $V(n,e)$. Consequently, $\dim(X^{\pm})\leq n$. 

We are now in a position to determine the weight of $\varphi$. From \cite[Lemma 2.2]{Ilaria3}, we have 
\begin{equation}\label{illaria}
    \wt(\varphi)=\frac{1}{q^2-1}\sum_{\substack{u\in\hat{X}_1(V)\\ \varphi_u\neq0}}\wt(\varphi_u).
\end{equation}

Suppose that $u$ is not an eigenvector of $T_{\varphi}$. From Lemma \ref{weightC_1}, for $e\in\{0,2\}$,  we have 
\begin{equation*}
    \wt(\varphi_u)=\begin{cases}
        q^{2n-4+e} & \eta(T_{\varphi}u)=0 \\
        q^{2n-4+e}+(1-e)q^{n-2 +\frac{e}{2}} & \eta(T_{\varphi}u)\neq0.
    \end{cases}
\end{equation*}

Let 
\begin{align}
    A'&=\#\{u \in \hat{X}_1(V) \colon  u \text{ non-eigenvector of } T_{\varphi}\},\\
    B &= \# \{u \in \hat{X}_1(V) : \eta(T_{\varphi}u)\neq0\}.
\end{align}
Note that if $u$ is an eigenvector of $T_{\varphi}$ then $\eta(T_{\varphi}u)=0$.  Using Equation \eqref{illaria} we get
\begin{equation}\label{weight}
  \wt(\varphi)=\frac{1}{q^{2}-1}[q^{2n-4+e}A' +(1-e)q^{n-2+\frac{e}{2}}B].
\end{equation}

% The notion of higher weights was first introduced in \cite{Wei} due to its application in cryptography and coding theory. Let $C$ be a $k$-dimensional subspace of the $n$-dimensional vector space $\bF_q^n$ over the finite field $\bF_q$. We call $C$ a linear $[n,k]_q$-code.

% The last section of our work is dedicated to the study of the first $n+e-1$ higher weights of $C_2(V(n,e))$. 
\section{Weights of decomposable and \texorpdfstring{$\eta$}{}-symplectic codewords} \label{dec-symplectic}
% We begin this section by determining the weights of decomposable codewords. 
\subsection{Weights of decomposable codewords}\hfill \\
In this subsection, we study the weight of decomposable codewords in $C_2(V(n,e))$ for $e=0,2$.  Let $\varphi\in\wedge^2V^*$ be a nonzero decomposable form, and let $U_\varphi$ be the two-dimensional subspace of $V$ represented by $\varphi^\sharp$. There are exactly five possibilities for the  (possibly degenerate) quadratic space $(U_\varphi, \eta|_{U_\varphi})$ as mentioned in \S  \ref{introduction}, namely isotropic, $[1]$-decomposable, $[1^\ep]$-decomposable, hyperbolic and elliptic, for which the $\mG(V)$-orbit of $\varphi$ has the following representatives

\begin{equation}
\begin{aligned}
\varphi_1&=b^1\wedge b^3 \\ \varphi_2&=b^1\wedge(b^3+b^4)\\
 \varphi_3&=b^1\wedge(b^3+\epsilon b^4)\\ 
 \varphi_4&=(b^1\wedge b^2)\\ 
 \varphi_5&=(b^1+b^2)\wedge(b^3-\epsilon b^4).
\end{aligned}    
\end{equation}
For a decomposable form $\varphi$, let $T_\varphi$ be the associated endomorphism of $V$. We consider 
\begin{align*}
    C&=\#\{u \in\hat{X}_1(V) \colon  u \text{ eigenvector of }T_{\varphi}\}\\
    D &= \# \{u \in\hat{X}_1(V) : \eta(T_{\varphi}u)=0\}. 
\end{align*}
Substitute 
\begin{align*}
A'=(q^{n}-1)(q^{n+e-1}+1)-C\\ 
B=(q^{n}-1)(q^{n+e-1}+1)-D,
\end{align*}
in Equation \eqref{weight}, we get 
\begin{equation}\label{wt1}
    \wt(\varphi)=\frac{q^{n-2}}{q^2-1}[(q^{n-2+e}+(1-e)q^{e/2})(q^{n}-1)(q^{n+e-1}+1)-q^{n-2+e}C-(1-e)q^{e}D].
\end{equation}
We now use Equation \eqref{wt1}, to determine the weights of decomposable forms. We first consider the isotropic form $\varphi_1=b^1\wedge b^3$. Let $u=\sum_{i=1}^{2n+e}x_i b_i\in V$. Then 
\begin{align*}
i_u\varphi_1=x_1b^3-x_3b^1
\quad \text{ and }\quad T_{\varphi_1}u=x_1b_4-x_3b_2.
\end{align*}
 Let $\lambda$ be an eigenvalue of $T_{\varphi}$. As $T_{\varphi_1}^2=0$, zero is the only possible eigenvalue of $T_{\varphi}$. If $\lambda=0$ then $x_1=x_3=0$. Hence $u=x_2 b_2+ x_4 b_4+\sum_{i=5}^{2n+e}(x_i b_i)$. The number of such nonzero isotropic vectors $u$ is
\[C=(q^{n-2}-1)(q^{n-3+e}+1)\cdot q^2+1\cdot (q^2-1)=q^{2n-3+e}+q^n-q^{n-1+e}-1.\]
Since $\eta(T_{\varphi}u)$ is always equal to 0, we have the cardinality of such isotropic vectors to be $D=(q^n-1)(q^{n+e-1}+1)$. Substituting values of $C$ and $D$ in the Equation \eqref{wt1}, we obtain \[\wt(\varphi_1)=q^{4n+2e-7}.\]

We use similar calculations to compute the weights of all decomposable forms lying in different $\mG$-orbits. The results are summarized in the following table.
\begin{table}[H]
\centering
\footnotesize
    \begin{tabular}{c|c|c|c}
Type &$\varphi$   & $\frac{\wt(\varphi)}{q^{4n-7}}$ for  $e=0$  & $\frac{\wt(\varphi)}{q^{4n-3}}$ for $e=2$  \\\hline
 isotropic &$b^1\wedge b^3$  & $1$ & $1$\\ 
 $[1]$-decomposable &$b^1\wedge(b^3+b^4)$ & $1+q^{-(n-2)}$ & $1-q^{-(n-1)}$\\
 $[1^\ep]$-decomposable & $b^1\wedge(b^3+\epsilon b^4)$  & $1+q^{-(n-2)}$ & $1-q^{-(n-1)}$ \\
hyperbolic & $b^1\wedge b^2$ & $(1+q^{-(n-2)})(1-q^{-(n-1)})$ & $(1-q^{-(n-1)})(1+q^{-n})$ \\
elliptic & $(b^1+b^2)\wedge(b^3-\epsilon b^4)$ &$(1+q^{-(n-2)})(1+q^{-(n-1)})$ & $(1-q^{-(n-1)})(1-q^{-n})$
 \end{tabular}
\caption{Weights of decomposable codewords}
\label{table: dec_wts}
\end{table}
 For completeness, we also reproduce here, the weights of decomposable codewords of $C_2(V(n,1))$ from \cite[Theorem 3.7]{Ilaria3}).
\begin{table}[H]
\centering
\footnotesize
    \begin{tabular}{c|c|c}
type & $\mG \cdot \varphi$   & $\frac{\wt(\varphi)}{q^{4n-5}}$ for  $e=1$ \\           \hline   isotropic &                          $b^1\wedge b^3$  & $1$\\ 
$[1]$-decomposable & $b^1\wedge(b^3+b^4)$ & $1-q^{-(n-1)}$\\

$[1^\ep]$-decomposable & $b^1\wedge(b^3+\epsilon b^4)$  & $1+q^{-(n-1)}$ \\
 
hyperbolic & $b^1\wedge b^2$ & $1-q^{-2(n-1)}$ \\

elliptic & $(b^1+b^2)\wedge(b^3-\epsilon b^4)$ & $1-q^{-2(n-1)}$
 \end{tabular}
\end{table}

The next lemma lists the minimum and second minimum weights among decomposable codewords.
\begin{lem}\label{decomposable} For $V=V(n,e)$, the minimum weight among the decomposable codewords of $C_2(V)$ is
  \[ q^{(4n-7 +2e)} \prod_{i=1}^{e}(1-q^{-(n-2+i)}),\]  and is attained only for $e$-decomposable codewords.\\

  The second minimum weight among decomposable codewords
of $C_2(V)$ is
  % \[ q^{(4n-7 +2e)} (1-q^{-(n-1)})\prod_{i=e}^{\min{\{e,1}\}}(1+q^{-(n-2-i)})=\begin{cases}
  %      q^{4n-7}-q^{3n-6}
  %      +q^{3n-5}-q^{2n-4} &\text{ if $e=0$}\\
  %      q^{4n-5}-q^{2n-3} &\text{ if $e=1$}\\
  %      q^{4n-3}-q^{3n-4} &\text{ if $e=2$}
  %  \end{cases}\]   
   
     \[ q^{(4n-7 +2e)} (1-\frac{1}{q^{n-1}})\prod_{i=e}^{\min{\{e,1}\}}(1+\frac{1}{q^{n-2-i}})=\begin{cases}
       q^{4n-7}-q^{3n-6}
       +q^{3n-5}-q^{2n-4} &\text{ if $e=0$}\\
       q^{4n-5}-q^{2n-3} &\text{ if $e=1$}\\
       q^{4n-3}-q^{3n-4} &\text{ if $e=2$}
   \end{cases}\]    
  For $e=0$, it is attained only for hyperbolic codewords. For  $e=1$,
  it is attained for hyperbolic and elliptic codewords. For $e=2$, it is attained only for $1$-decomposable codewords. %equals $q^{4n-5}(1-q^{-2(n-1)})$  . %equals $q^{4n-3}(1-q^{-(n-1)})$ and\end{enumerate}
\end{lem}

\subsection{Weights of \texorpdfstring{$\eta$}{}-symplectic codewords}
% In the next three subsections, we study the weights of indecomposable forms and, as a consequence, determine the minimum and second minimum weights of the polar Grassmann code $C_2(V(n,e))$ for $e=0,1,2$. 
\begin{lem} \label{lem_symplectic} Given $\varphi \in \wedge^2 V^*$ where $V = V(n,[e])$, the following conditions are equivalent:
\begin{enumerate}
    \item The subspace Rad$(\varphi) \simeq [e]$, and there is a pair of complementary maximal isotropic subspaces $W^{\pm}$ of Rad$(\varphi)^\perp \simeq V(n,0)$,  such that $T_\varphi$ has exactly two non-zero eigenvalues $\pm\lambda$ with corresponding eigenspaces $W^{\pm}$.
    \item   there is a standard basis  $b_1, \dots, b_{2n+e}$ of $V$ as in \eqref{eq:eta_canonical_form} with respect to which
\begin{equation}  \label{eq:symplectic}
\varphi=\begin{cases}
\lambda( \sum_{i=1}^n b^{2i-1}\wedge b^{2i}) & \text{ for }  e=0, 1\\
\lambda( \sum_{i=1}^n b^{2i-1}\wedge b^{2i}+ c  \, b^{2n+1}\wedge b^{2n+2} )& \text{ for }  e=2,
\end{cases}
\end{equation}
for the dual basis $b^1, \dots, b^{2n+e}$ of $V^*$ (and some $\lambda \in \bF_q^\times$ and some $c \in \bF_q$).
\end{enumerate}
    \end{lem}
    \begin{proof}
        $(2)  \Rightarrow (1)$: Here $\ker(T_\varphi)=\text{Span}\{b_{2n+1}, \cdots, b_{2n+e}\} \simeq [e]$, with  $\ker(T_\varphi)^\perp=\text{Span}\{b_{1}, \cdots, b_{2n}\} \simeq V(n,0)$. 
The linear map $T_\varphi$ has two nonzero eigenvalues $\pm \lambda$ with eigenspaces $W^+=\text{Span}\{b_1, b_3, \dots, b_{2n-1}\}$ and 
$W^-=\text{Span}\{b_2, b_4, \dots, b_{2n}\}$ which are complementary maximal isotropic subspaces. \\

$(1) \Rightarrow (2)$:   Let $\tilde{\mathcal{B}}: W^+ \times W^- \to \bF_q$ be the bilinear form obtained by restricting the bilinear form $\mathcal B: V \times V \to \bF_q$ to $W^+ \times W^-$. For $u \in W^+$, if $\tilde {\mathcal{B}}(u, W^-)=0$, then the span of $u$ and $W^-$ would be an $(n+1)$-dimensional isotropic subspace of $V$, contradicting the fact that the Witt index of $V$ is $n$. Thus the left-radical of $\mathcal{\tilde{B}}$ is $0_{W^+}$. Similarly, the right-radical of $\mathcal{\tilde{B}}$ is $0_{W^-}$. It follows that there is a basis $e_1, \dots, e_n$ of $W^+$ and a basis $f_1, \dots, f_n$ of $W^-$ such that $\tilde{\mathcal{B}}(e_i , f_j) = \delta_{ij}$. Taking $b_{2i-1}=e_i$ and $b_{2i}=f_i$, we have a standard basis $b_1, \dots, b_{2n}$ for a subspace $U \simeq V(n,0)$ of $V$. Since $T_\varphi(V)=U = \Rad(\varphi)^\perp$, we see that Rad$(\varphi) =U^\perp \simeq [e]$.  Let $b_{2n+1}, \dots, b_{2n+e}$ be a standard basis of the subspace $U^\perp \simeq [e]$ of $V$. The basis $b_1, \dots, b_{2n+e}$ is now a standard basis for $V$.
        
    \end{proof}
\begin{definition}\label{symplectic}
      For a quadratic space $(V, \eta)$ where $V \simeq V(n,e)$, we say that an element $\varphi$ of $\wedge^2 V^*$  is  $\eta$-\emph{symplectic}, if it satisfies any of the two equivalent conditions in Lemma \ref{lem_symplectic}
\end{definition} 
\begin{cor}
    For $V = V(n,e)$, the number of  $\eta$-symplectic projective codewords of $C_2(V)$ is 
\[   (1+q)(1+q^2) \dots  (1+q^{n +e-1})  q^{n(n-1 +2e)/2}/(\prod_{i=0}^{e-1} (q^i+1)) \]    
\end{cor}
\begin{proof}
 By Lemma \ref{lem_symplectic}, the number of $\eta$-symplectic projective codewords is the number of $V(n,0)$ in $V(n,e)$, multiplied by the number of ways to pick a pair $\{W^+, W^-\}$ of complementary maximal isotropic subspaces of $V$.
The number of $V(n,0)$ in $V(n,e)$ (which is the same as the number of $[e]$ in $V(n,[e])$) is $1$, $q^n(q^n+1)/2$, $q^{2n}(q^n+1)(q^{n+1}+1)/(2 (q+1))$ according as $e=0,1,2$, or in other words it is 
\[ q^{en} \prod_{i=0}^{e-1} \frac{(q^{n+i}+1)}{(q^i+1)}.  \]
 The number of ways of picking $W^+$ is $|X_n(V(n,0))|$ which by \eqref{eq:X_k}  is 
 \[ 2(1+q)(1+q^2) \dots  (1+q^{n-1}).\]
 Having chosen $W^+$, the complementary maximal isotropic subspace $W^-$ can be chosen in $q^{n(n-1)/2}$ ways (the number of alternating $n \times n$ matrices). To make the pair $(W^+, W^-)$ unordered, we must divide by $2$ to get 
 \[ q^{n(n-1)/2} (1+q)(1+q^2) \dots  (1+q^{n-1}).\] Therefore, the number of $\eta$-symplectic projective codewords is
 \begin{multline*}
        \left( q^{n(n-1)/2} (1+q)(1+q^2) \dots  (1+q^{n-1}) \right) \cdot   q^{en} \prod_{i=0}^{e-1} \frac{(q^{n+i}+1)}{(q^i+1)} \\ = q^{n(n-1+2e)/2} (1+q)(1+q^2) \dots  (1+q^{n+e-1})/(\prod_{i=0}^{e-1} (q^i+1)). 
   \end{multline*}
\end{proof}
 We now compute the weights of $\eta$-symplectic codewords of $C_2(V)$. 

\begin{lem}\label{symplecticlemma}
     For $V = V(n,e)$, the weight of any  $\eta$-symplectic codeword  of $C_2(V)$ is:
    \[\frac{q^{4n-7+2e}(1-q^{-n})(1-q^{-(n-1)})}{(1-q^{-2})}.\]
\end{lem}
\begin{proof}
    Let $\varphi$ be a projective  $\eta$-symplectic codeword given by \eqref{eq:symplectic} (with $\lambda =1$). Let 
    $u=\sum_{i=1}^{2n+e} x_i b_i $,
    then 
    \[\imath_u\varphi=
   \sum_{i=1}^n(x_{2i-1}b^{2i}-x_{2i}b^{2i-1} )+ \begin{cases}
0&\text{for $e\in\{0, 1\}$}\\
   c( x_{2n+1}b^{2n+2}-x_{2n+2}b^{2n+1})&\text{for $e=2$, }\end{cases}\]
    \[ \text{ and }
    T_{\varphi}u=  \sum_{i=1}^{n} (x_{2i-1}b_{2i-1}-x_{2i}b_{2i} )+  \begin{cases}
   0&\text{for $e \in\{0, 1\}$} \\
   c((\frac{-x_{2n+1}}{\epsilon})b_{2n+2}-x_{2n+2}b_{2n+1})&\text{for $e=2$.}
   \end{cases}\]

   For $e \in\{0,2\}$ the expression for wt$
   (\varphi)$ is:
    \begin{equation*}
  \wt(\varphi)=\frac{1}{q^{2}-1}[q^{2n-4+e}A' +(1-e)q^{n-2+\frac{e}{2}}B],
\end{equation*}where \begin{align*}
    A'&=\#\{u \in \hat{X}_1(V(n,e))\colon  u \text{ non-eigenvector of }T_{\varphi}\},\\
    B &= \# \{u \in\hat{X}_1(V(n,e)) : \eta(T_{\varphi}u)\neq0\}.
\end{align*}
    We have to compute the quantities $A'$ and $B$. We first count the eigenvectors of $T_{\varphi}$, i.e., $T_{\varphi}u=\lambda u$. There are no isotropic eigenvectors corresponding to $\lambda=0$, while the eigenvalues $1$ and $-1$ contribute a total of $2(q^n-1)$ eigenvectors, which are also isotropic. Therefore,
\[
A'=(q^n-1)(q^{n+e-1}+1)-2(q^n-1)=(q^n-1)(q^{n+e-1}-1).
\]
To compute $B$, we first count the vectors $u\in \hat{X}_1(V(n,e))$ satisfying $\eta(T_{\varphi}u)=0$. This number is exactly $|\hat{X}_1(V(n,0))|$. Thus,
\[
B=(q^n-1)(q^{n+e-1}-q^{n-1}).
\]
The result follows by substituting values of $A'$ and $B$ in the formula $\wt(\varphi)$.\\

For $e=1$, the expression for $\wt(\varphi)$ is  as in (\cite[Equation 9]{Ilaria3}) given by \begin{equation}\label{e1}
        \wt(\varphi)=q^{4n-5}-q^{3n-4}+\frac{q^{n-2}}{q^2-1}((q^{n-1}-1)A+B+2C),
    \end{equation}
 where the entries $A, B$ and $C$ are as follows
 \begin{align*}
  A&=q^{2n-2}-1-\#\{u\in \hat{X}_1(V(n,1)) \colon u \text{ is an eigenvector }T_{\varphi} \},\\
    B&=\#\{u: u, T_{\varphi}u \in \hat{X}_1(V(n,1)),  u \text{ non-eigenvector of }T_{\varphi} \},\\
    C&=\#\{u: u\in \hat{X}_1(V(n,1)),  u \text{ non-eigenvector of }T_{\varphi} \text{ and } \eta(T_{\varphi}u) \text{is a non-square}\}.
   \end{align*}
 The number of  isotropic eigenvectors is $2(q^n-1)$, therefore 
\[
A=(q^{2n-2}-1)-2(q^n-1)=q^{2n-2}-2q^n+1.
\]
Note that $C=0$. Further, if $u, T_{\varphi}u \in \hat{X}_1(V(n,1))$, then $x_{2n+1}=0$. The counting of such $u$ is exactly $|\hat{X}_1(V(n,0))|$, but we also need to remove eigenvectors of $T_{\varphi}$ from this. Therefore, \[B=(q^n-1)(q^{n-1}+1)-2(q^n-1)=(q^n-1)(q^{n-1}-1).\] Substituting the values in Equation \eqref{e1}, we get the result.
    \end{proof}

\section{Minimum distance and second minimum weight of \texorpdfstring{$C_2(V)$}{}}\label{minimum} 
In this section, we analyze the weights of codewords that are neither decomposable nor $\eta$-symplectic and use this analysis to determine the minimum and second minimum weights of $C_2(V)$. We show that the codewords attaining these weights are either decomposable or $\eta$-symplectic. Let $\varphi$ be a codeword of $C_2(V(n,e))$ and $T_{\varphi}$ be the linear map associated with it. Let $r\in\mathbb{N}$ be such that 
\[\dim\Rad(\varphi)=\dim \ker (T_{\varphi})=2(n-r)+e,\] where $\varphi$ can be considered as
a alternating 2-form (see \S \ref{sec_C_2}).

\subsection{For polar Grassmann code \texorpdfstring{$C_2(V(n,0))$}{}}\label{e=0}\hfill \\
In this subsection, we will study the minimum and second minimum weights of the line polar Grassmann codes $C_2(V)$ for the hyperbolic case  $V\simeq V(n,0)$.
\begin{prop}\label{e=0,n>=4}
     For $V=V(n,0)$ with $n\geq 4$, the weight of an indecomposable vector is %We recall from Lemma \ref{decomposable} that the minimum weight and second minimum weight among decomposable codewords are  $q^{4n-7}$ and  respectively.
    \begin{enumerate}
        \item strictly greater than the second minimum weight of decomposable codewords, namely $q^{4n-7}(1+q^{-(n-2)})(1-q^{-(n-1)})$, for $n>4$. 
        \item  greater than or equal to the second minimum weight of decomposable codewords, i.e., $q^4(q^2+1)(q^3-1)$, with equality only for $\eta$-symplectic codewords.
           
    \end{enumerate} 
    \end{prop}
    
    \begin{proof}
   Let
\[
       A=q^{2n-3}-q^{n+1}+2q^n-q^{n-2}+q^2-2-\#\{u: u\in \hat{X}_1(V), u \text{ is an eigenvector of $T_\varphi$}\}.
   \]
  \noindent Since $ A'=\#\{u \in \hat{X}_1(V(n,0)) \colon  u \text{ non-eigenvector of } T_{\varphi}\}$, we have
  \begin{align*}A'=A+(q^{n-2}+1)(q^{n-1}-1)(q^2-1),
  \end{align*}
  the expression of weights in \eqref{weight} can be rewritten as
\begin{equation}\label{hyperbolic}
    \wt(\varphi)=q^{2n-4}(q^{n-2}+1)(q^{n-1}-1)+\frac{q^{n-2}}{q^2-1}(q^{n-2}A+B).
\end{equation}
Since $B \geq 0$, it suffices to establish a suitable lower bound for $A$. Since every eigenvector corresponding to a nonzero eigenvalue is isotropic, we have
\begin{equation}\label{A}
    A= q^{2n-3}-q^{n+1}+2q^n-q^{n-2}+q^2-2-\sum_{\lambda\in \Spec(T_{\varphi})}(\#V_{\lambda}-1)-\#(\ker(T_{\varphi}) \cap \hat{X}_1(V)).
\end{equation}

For $r>1$, we have
\[\#(\ker(T_{\varphi}) \cap \hat{X}_1(V))\leq \# \ker (T_{\varphi})-1= q^{2n-2r}-1.\]

\noindent We distinguish two cases according to whether $\Rad(\varphi)$ contains a nonzero isotropic vector. 

\noindent\textbf{Case 1. } Let $u\in \Rad(\varphi)$ be a nonzero isotropic vector. Then $X^+\oplus \Span(u)$ is a totally isotropic subspace and hence $\D(X^{\pm})\leq n-1$. Since $r>1$, we can lower bound $A$ in \eqref{A} as follows, 
\begin{equation}\label{positive}
    \begin{split}
        A &\geq q^{2n-3}-q^{n+1}+2q^n-q^{n-2}+q^2-2-2(q^{n-1}-1)-q^{2n-2r}+1\\
         &\geq q^{n-2}(q^{n-1}+2q^2-q^3-2q-q^{n-2}-1)+q^2+1\\
         &=q^{n-2}(q^2(q-1)(q^{n-4}-1)+(q-1)^2-2)+q^2+1.
    \end{split}
\end{equation}
Since $q\geq3$ and $n\geq4$, the last expression is positive. Therefore $A>0$ and \eqref{hyperbolic} yields \[\wt(\varphi)>q^{2n-4}(q^{n-2}+1)(q^{n-1}-1).\]

 %Since its dimension is $2(n-r)$, the classification of quadratic spaces over finite fields gives the following possibilities:
%\begin{itemize}
%\item $r=n$ and $\Rad(\varphi)={0}$;
%\item $r=n-1$ and $\Rad(\varphi)\cong V(0,2)$.
%\end{itemize}
\noindent\textbf{Case 2. }Suppose that $\Rad(\varphi)$ is anisotropic. Then $\#(\ker(T_{\varphi}) \cap \hat{X}_1(V))=0$, and \eqref{A} gives
\begin{equation}
    \begin{split}
        A &\geq q^{2n-3}-q^{n+1}+2q^n-q^{n-2}+q^2-2-2(q^{n}-1)\\
        &=  q^{n-2}(q^{n-1}-q^3-1)+q^2.
    \end{split}
\end{equation}
The lower bound is positive for $n>4$ and vanishes for $n=4$. Suppose now that $n=4$. The number of positive eigenvalues can be $l=1,2,3 \text{ or } 4$.  We now analyse the quantity $A$ for different values of $l$ and corresponding eigenspaces. For $l=2$, each eigenspace has at most dimension 2, so $A>0$. The same argument applies when $l=3,4$. When $l=1$, 
 $V_{\lambda}$ and $V_{-\lambda}$ are two four-dimensional isotropic eigenspaces. In this case, $\varphi$ is an $\eta$-symplectic codeword by Lemma \ref{lem_symplectic},  and hence  $\wt(\varphi)=q^4(q^2+1)(q^3-1).$ 
 by  Lemma \ref{symplecticlemma}.

%\noindent Finally, suppose that $r=n-1$ and $\Rad(\varphi)=V(0,2)$. Then $\#(\ker(T_{\varphi}) \cap \hat{X}_1(V)=0$ and 
%\begin{align*}
 %   A  & > q^{2n-3}-q^{n+1}+2q^n-q^{n-2}+q^2-2-2(q^{n-1}-1)\\
 %   & = q^{n+1}\bigl(q^{n-4}-1\bigr)
%+q^{n-2}(q-1)(q+1)
%+q^{n-1}(q-2)
%+q^2.
%\end{align*}
%The latter is positive  for $n\geq4$ and $q\geq3$. 
\end{proof}
\begin{prop}\label{e=0,n=3}
   For $V=V(3,0)$, the weight of an indecomposable codeword is strictly greater than $q^5$, which is the minimum weight among decomposable codewords, unless 
    the codeword is    $\eta$-symplectic, in which case $\wt(\varphi)=q^5-q^2$. 
\end{prop}
\begin{proof}
    Let 
\begin{equation*}
    A= 2q^{3}-q^{2}-1-\#\{u \in \hat{X}_1(V) \colon  u \text{ is an eigenvector of }T_{\varphi}\}.
\end{equation*}
Since $|\hat X_1(V)|=(q^3-1)(q^2+1),$ we get $A'=A+q^{3}(q^2-1)$. Substitute $A'$ in Equation \eqref{weight} we have
\begin{equation*}
\wt(\varphi)=q^{5}+\frac{q}{q^2-1}(qA+B).
\end{equation*} 
We consider whether $\Rad(\varphi)$ contains non-zero isotropic vectors or not.

\noindent\textbf{Case 1. }If $u\in \Rad(\varphi)$ is nonzero isotropic vector, then $\D(X^{\pm})\leq 2$ and
\begin{equation*}
    \begin{split}
        A &\geq 2q^3-q^{2}-1-2(q^2-1)-q^{6-2r}+1\\
        &= q^{6-2r}(q^{2r-3}-1)+q^{2}(q-3)+2.
    \end{split}
\end{equation*}
For $r\geq2$, we have $A>0$.

\noindent\textbf{Case 2. } In case, every nonzero vector in $\Rad(\varphi)$ is anisotropic, we see that
\[A\geq 2q^3-q^2-1-2(q^3-1)=-q^2+1.\]
As the latter is negative, we further analyse this case. For $n=3$, the number of eigenvalues can be $l=1,2 \text{ or } 3$. If $l=3$, all six eigenspaces have dimension 1 hence
\begin{equation*}\label{ineqa}
    A=2q^3-q^2-1-6(q-1)=q(2q^2-q-6)+5.
\end{equation*}
We get $A>0$ whenever $q\geq3$. When $l=2$, each eigenspace has dimension at most 2. If the dimension is 1, then  $A= 2q^3-q^2-1-4(q-1)=q(2q^2-q-4)+3$. Hence $A>0$. Without loss of generality, let $\dim(V_{\pm \lambda_1})= 2$ and $\dim(V_{\pm \lambda_2})= 1$, then 
\[A=2q^3-q^2-1-2(q^2-1)-2(q-1)=(q^2-1)(2q-3).\] Hence $A>0$ for $q\geq3$. 

Now suppose that $l=1$, the possible values of $\dim(V_{\pm\lambda_1})$ are 1, 2, and 3. When $\dim(V_{\pm\lambda})$ is 1 or 2, $A>0$ follows directly from the preceding two inequalities. If $\dim(V_{\pm\lambda})=3$ then $\varphi$ is $\eta$-symplectic by Lemma \ref{lem_symplectic}, and hence $\wt(\varphi)=q^5-q^2$  by Lemma \ref{symplecticlemma}.
\end{proof}
     \begin{prop}\label{e=0,n=2}
   For $V=V(2,0)$, the weight of an indecomposable codeword is strictly greater than $q$, which is the minimum weight among decomposable codewords, unless the codeword is $\eta$-symplectic, in which case its weight is $(q-1)$.%\textcolor{red}{The weight spectrum of $C_2(V(2,1))$ is $\{q-1,q,q+1, 2q-2, 2q-1, 2q, 2q+1,2q+2 \}$.}
      \end{prop}
    \begin{proof}
       Let 
\begin{equation*}
    A= q^2-1-\#\{u\in \hat{X}_1(V(n,0)) \colon u \text{ is an eigenvector of } T_{\varphi}\}.
\end{equation*}
Since $
|\hat X_1(V)|=(q^2-1)(q+1)$  we have $A'=A+q(q^2-1)$.
 Now substitute $A'$ in Equation \eqref{weight} to get 
\begin{equation*}
\wt(\varphi)=q+\frac{1}{q^2-1}(A+B).
\end{equation*}
Since $B\geq0$, we analyze $A$. Since $r \geq 2$, Rad$(\varphi)$ has dimension $2(n-r)=0$.

Since  $n=2$, the number of nonzero eigenvalues can be $l=1,2$. Let $l=2$, i.e., all four eigenspaces $V_{\pm \lambda_1}$ and $V_{\pm \lambda_2}$ have dimension 1. Then \[A\geq q+q^2-q-1-4(q-1)=q(q-4)+3>0.\] Note that, for $q=3$, the number of eigenspaces cannot be 4. Further, if $l=1$, then $\dim(V_{\pm\lambda_1})$ is either 1 or 2. If $\dim(V_{\pm\lambda_1})=1$, then \[A\geq q+q^2-q-1-2(q-1)=(q-1)^2>0.\]

If $\dim(V_{\lambda})=\dim(V_{-\lambda})=2$,  then $\varphi$ is $\eta$-symplectic by Lemma \ref{lem_symplectic}, and hence $\wt(\varphi)=(q-1)$  by Lemma \ref{symplecticlemma}. 
\end{proof}

\subsubsection{Proof of Theorems \ref{min_dist} and \ref{second_min_wt} for $e=0$} \hfill \\Proposition \ref{e=0,n>=4} asserts that for  $n \geq4$, the minimum weight is $q^{4n-7}$ and is realized only for isotropic codewords. Proposition \ref{e=0,n>=4} asserts that for $n \geq 4$, the second minimum weight is $q^{4n-7}(q^{-(n-2)}+1)(1-q^{-(n-1)})$ and is realized only for  decomposable hyperbolic codewords if $n>4$, and also for $\eta$-symplectic codewords, if $n=4$. By Propositions \ref{e=0,n=3} and \ref{e=0,n=2}, the minimum weights of $C_2(V(3,0))$ and $C_2(V(2,0))$ are $(q^5-q^2)$ and $(q-1)$ respectively, and are attained only by $\eta$-symplectic codewords. The corresponding second minimum weights are $q^5$ and $q$, respectively, and are attained only by isotropic codewords.

%\begin{proof}
%For $n\geq 4$, the assertions follow from parts (1) and (2) of Proposition \ref{e=0}.

%minimum weight of a decomposable codeword is $q$ from Table \ref{table: dec_wts}, and from Proposition \ref{e=0,n=2,3} the minimum weight of an indecomposable codeword is $q-1$ realized by the forms in  $\mG \cdot (b^1\wedge b^2+ b^3\wedge b^4)$.

%Similarly for  $n=3$, the minimum weight of a decomposable codeword is $q^5$ from Table\ref{table: dec_wts}, and by Proposition \ref{e=0,n=2,3} the minimum weight of indecomposable codeword is $q^5-q^2$ realized by the forms in $\mG \cdot (b^1\wedge b^2+ b^3\wedge b^4 +b^5\wedge b^6)$.

%The last two statements are direct consequences of Lemma \ref{decomposable} and Proposition \ref{e=0,n>3}.
%\end{proof}

\subsection{For polar Grassmann code \texorpdfstring{$C_2(V(n,2))$}{}}\label{e=2}\hfill

In this subsection, we first study the weights of indecomposable forms and then state the minimum and second minimum weights of the line polar   Grassmann code for the elliptic case $V\simeq V(n,2)$.
\begin{prop}\label{second_mine=2}
For $V = V(n,2)$ with $n\geq 3$, the 
weight of an  indecomposable codeword  is strictly greater than the second minimum weight among  decomposable codewords namely $q^{4n-3}(1-q^{-(n-1)})$.
\end{prop}
\begin{proof}
Let us define 
\begin{align*}
    A'&=\#\{u \in \hat{X}_1(V)\colon  u \text{ non-eigenvector of }T_{\varphi}\}\\
    B &= \# \{u \in \hat{X}_1(V) \colon \eta(T_{\varphi}u)\neq0\}\\
    E&=\#\{u \in \hat{X}_1(V) \colon  u \text{ is not an eigenvector of }T_{\varphi} \text{ and }\eta(T_{\varphi}u)=0 \}. 
\end{align*} 
Since $\eta(T_{\varphi}u)=0$ for every isotropic eigenvector $u$, we have $A'=B+E$. Substituting this identity into \eqref{weight} we obtain
\begin{equation}\label{A'}
    \wt({\varphi})=\frac{1}{q^2-1}[(q^{2n-2}-q^{n-1})A' + q^{n-1}E].\end{equation}
Set
\begin{equation*}
    A=(q^{2n-1}+q^n-q^{n+1}-1)-\#\{u\in \hat{X}_1(V) \colon u \text{ is an eigenvector of } T_{\varphi} \}.
\end{equation*} 
Since $A'=A+ q^{2n-1}(q^2-1)$, it follows that form \eqref{A'}
\begin{equation}\label{e=2:n}
    \wt(\varphi)=q^{3n-2}(q^{n-1}-1)+\frac{q^{n-1}}{q^2-1}[(q^{n-1}-1)A+E]
\end{equation}
Now since $E\geq 0$, we need to analyse 
\begin{equation}\label{A1}
    A=(q^{2n-1}+q^n-q^{n+1}-1)-\sum_{\lambda\in \Spec(T_{\varphi})}(\#V_{\lambda}-1)-\#(\ker(T_{\varphi}) \cap \hat{X}_1(V)).
\end{equation}
We consider whether $\Rad(\varphi)$ contains non-zero isotropic vectors or not.

\noindent\textbf{Case 1. } Let $u\in\Rad(\varphi)$ be a non-zero isotropic vector $u$. Then $X^+\oplus \Span(u)$ and $X^-\oplus \Span(u)$ are totally isotropic spaces and $\dim(X^{\pm})\leq n-1$.  As
$\dim\ker(T_{\varphi})=2n-2r+2$ and $r\geq2$, Equation \eqref{A1} yields, 
\begin{equation*}
  \begin{split}
      A &\geq(q^{2n-1}+q^n-q^{n+1}-1)-2(q^{n-1}-1)-q^{2n-2r+2}+1\\
    %&=q^{n-1}(q^n-q^2+q-q^{n-2r+3}-2)+2\\
    &\geq q^n-q^2+q-q^{n-1}-2=q(q-1)(q^{n-2}-1)-2. \end{split}  \end{equation*}

For $n\geq 3$, $A>0$. 

\noindent\textbf{Case 2. }Now suppose that every nonzero vector in $\Rad(\varphi)$ is anisotropic. Then $\ker(T_{\varphi})\cap \hat{X}_1(V(n,2))=\emptyset$ and $\dim(X^{\pm})\leq n$, consecutively 
\[\sum_{\lambda\in \Spec(T_{\varphi})}(\#V_{\lambda}-1)\leq 2(q^n-1).\]
Substitute this to Equation \eqref{A1} we get 
\begin{equation*}
    \begin{split}
    A&\geq(q^{2n-1}+q^n-q^{n+1}-1)-2(q^n-1)\\
    %&= q^{2n-1}-q^{n}-q^{n+1}+1\\
    &=q^{n}(q^{n-1}-q-1)+1.
\end{split}
\end{equation*}
The latter is always positive  $A>0$ whenever $n\geq3$. Therefore, it follows that $\wt(\varphi)>q^{4n-3}-q^{3n-2}$.
\end{proof}
\begin{prop}\label{second_mine=2,n=2}
For $V(2,2)$, the weight of an indecomposable codeword of $C_2(V)$ is greater than or equal to the second minimum weight among decomposable codewords, namely  $(q^{5}-q^4)$ with equality for $\eta$-symplectic codewords and  $\varphi$ for which Rad$(\varphi)=\ker(T_\varphi)$ is a $2$-dimensional isotropic subspace of $V$ and  $T_\varphi^2(V)=\ker(T_\varphi)$. 
\end{prop}
\begin{proof}
For $n=2$, by Equation $\eqref{e=2:n}$ we have 
\begin{equation}
    \wt(\varphi)=q^{4}(q-1)+\frac{q^{n-1}}{q^2-1}[(q^{n-1}-1)A+E],
\end{equation}
where $A$ and $E$ are as follows\begin{align*}
     A&=(q^2-1)-\sum_{\lambda\in \Spec(T_{\varphi})}(\#V_{\lambda}-1)-\#(\ker(T_{\varphi}) \cap \hat{X}_1(V)) \\
     E&=\#\{u \in \hat{X}_1(V) \colon  u \text{ is not an eigenvector of }T_{\varphi} \text{ and }\eta(T_{\varphi}u)=0 \}
\end{align*}
We have $r \in \{2,3\}$,  we need to study the following cases
\begin{itemize}
\item when $\Rad(\varphi)$ contains a non-zero isotropic vector, i.e., $\Rad{\varphi} \simeq V(1,0),  (\bF\oplus[1])$  $\bF\oplus[1^{\epsilon}]$ or $\bF^2$
\item when every nonzero vector in $\Rad(\varphi)$ is anisotropic, i.e., either $\Rad{\varphi}\simeq V(0,2)$ or Rad$\varphi=\{0_V\}$.
\end{itemize}
\noindent\textbf{Case 1.} The quantity $\#(\ker(T_{\varphi}) \cap \hat{X}_1(V))$ is bounded above by $2(q-1)$, if $\Rad{\varphi} \simeq V(1,0)$, or by $(q-1)$ if $\Rad{\varphi} \simeq \bF\oplus[1]$ or $\bF\oplus[1^\ep]$. In either case  $\#(\ker(T_{\varphi}) \cap \hat{X}_1(V))  \leq 2(q-1)$. As $\Rad(\varphi)$ contains non-zero isotropic vectors so $\D(X^{\pm})\leq 1$, we get
\begin{equation*}
  \begin{split}
      A &\geq(q^3+q^2-q^3-1)-2(q-1)-2(q-1)\\
    &=q(q-4)+3 >0.
  \end{split}  
\end{equation*}
Hence $A> 0$, for all $q>3$. 
    For $q=3$, we have $A=0$ when $\Rad{\varphi} \simeq V(1,0)$ and dim$(X^{\pm})=1$. In this case, $W = (\text{Rad}(\varphi))^\perp \simeq V(1,2)$, with $X^{\pm}$ being maximal isotropic subspaces of $W$. By Lemma  \ref{lem_symplectic}, 
    there is a standard basis  $\{b_1, \dots, b_4\}$ of $W\simeq V(1,2)$ such that
    \[\varphi = b^1 \wedge b^2 + c b^3 \wedge b^4\] for some $c \in \bF_q$. We extend the basis of $W$ to a basis $\{b_1, \dots, b_6\}$ of $V$, where $\{b_5, b_6\}$ span Rad$(\varphi)$. We now see that the vector $u=b_6+b_1$ is in $\hat{X}_1(V)$,  $u$ is not an eigenvector of $T_{\varphi}$, and $T_{\varphi}u=b_1 \in \hat X_1(V)$, and hence  $E>0$. Therefore,  
    \[ \wt(\varphi)=q^5-q^4 + \tfrac{q E}{q^2-1} > (q^5-q^4),\]
    where $(q^5-q^4)$  is the second minimum weight among decomposable codewords. \\
    
    If $\Rad(\varphi)$ is a $2$-dimensional isotropic subspace, then, $T_\varphi(V)=\Rad(\varphi)^\perp  \simeq \bF^2 \oplus_\perp [2]$. The isotropic vectors in $T_\varphi(V)$ are just those in $\Rad(\varphi) \simeq \bF^2$. Therefore, there are no eigenvectors of $T_\varphi$ with non-zero eigenvalues, and hence $A=(q^2-1)-0 -(q^2-1)=0$. It now follows from the above formula $\wt(\varphi)=q^{4}(q-1)+\frac{q^{n-1}}{q^2-1}[(q^{n-1}-1)A+E]$ that $\wt(\varphi)=q^{4}(q-1)$ if and only if $E=0$. We may pick a standard basis $b_1, \dots, b_6$ of $V$ such that $\{b_1, b_3\}$ is a basis of Rad$(\varphi)$ and $\{b_1, b_3, b_5, b_6\}$ is a basis of $T_\varphi(V)=\Rad(\varphi)^\perp$. The condition for $E=0$ is that the inverse image $T_\varphi^{-1}(\text{Span}\{b_1, b_3\})$ has no nonzero isotropic vectors, i.e $T_\varphi^{-1}(\text{Span}\{b_1, b_3\}) = \text{Span}\{b_1, b_3, b_5, b_6\}$, or equivalently $T_\varphi (\text{Span}\{b_5, b_6\}) =(\text{Span}\{b_1, b_3\})$. In other words $T_\varphi^2(V)=\Rad(\varphi)$.

    %$Im$(T_{\varphi})=\Rad(\varphi)^{\perp}$ and ker$(T_{\varphi})=\Rad(\varphi)$. Let a nonzero vector $u\in\Rad(\varphi)$, and since $Rad(\varphi)\subset\Rad(\varphi)^{\perp}$, there exists $v$ such that $T_{\varphi}(v)=u$. We note that $\eta(u)=0=\eta(T_{\varphi}(v))$ and $T_{\varphi}(u)= T^2_{\varphi}(u)=0$.  

%     Let $B|_{\Rad{\varphi}}=x_1x_2$. Since ${b^{6^\sharp}}=-\frac{1}{\epsilon}b_6$ and $b^{5^\sharp}=b_5$, we have the matrix of $T_{\varphi}$ as\[
% T_{\varphi}=\begin{bmatrix}
% 0 & 0& 0& 0&0& 0\\
% 0& 0&0&0&0&0 \\
% 0&0 & \lambda&0&0&0 \\
% 0& 0& 0& -\lambda&0&0 \\
% \textbf{}0&0 & 0& 0& 0 & c\lambda\\
% 0& 0& 0& 0& -\frac{1}{\epsilon}c\lambda & 0
% \end{bmatrix}.
% \]Thus, $\varphi=b^3\wedge b^4 + cb^5\wedge b^6$, for $c\in \mathbb{F}_q$. The vector $u=b_1+b_3$ is in $\hat{X}_1(V)$,  $u$ is not an eigenvector of $T_{\varphi}$, and $\eta(T_{\varphi}u)=0$ so $E>0$. Therefore, we do not get a second minimum weight codeword as $\wt(\varphi)>q^7(q^2-1)$. 

\noindent\textbf{Case 2.} Suppose that every nonzero vector in $\Rad(\varphi)$ is anisotropic. For $n=2$, let $l=2$ be the positive eigenvalues and let $\lambda_1$ and $\lambda_2$ represent the two eigenvalue pairs. All four eigenspaces $V_{\pm \lambda_1}$ and $V_{\pm \lambda_2}$ have dimension 1.  In this case $q>3$ as $\#\{ \pm \lambda_1, \pm \lambda_2\}=4$. Then,
\[A\geq q^3+q^2-q^3-1-4(q-1)=q(q-4)+3 = (q-3)(q-1) >0.\]
Further, if $l=1$, then $\dim(V_{\pm\lambda})$ is either 1 or 2. If $\dim(V_{\pm\lambda})=1$, then \[A\geq q^3+q^2-q^3-1-2(q-1)=(q-1)^2> 0.\]
If $\dim(V_{\lambda})=\dim(V_{-\lambda})=2$, then
 then $\varphi$ is $\eta$-symplectic by Lemma \ref{lem_symplectic}, and hence $\wt(\varphi)=(q^5-q^4)$  by Lemma \ref{symplecticlemma}.

\end{proof}
\subsubsection{Proof of Theorems \ref{min_dist} and \ref{second_min_wt} for $e=2$} \hfill \\ For $e=2$, Lemma \ref{decomposable} asserts that the minimum weight is $q^{4n-3}(1-q^{-(n-1)})(1-q^{-n})$ and is realized only for $e$-decomposable, i.e., elliptic  codewords. The Propositions \ref{second_mine=2} and \ref{second_mine=2,n=2} assert that the second minimum weight is $(q^{4n-3}-q^{3n-2})$ and is attained only for $1$-decomposable codewords if $n \geq 3$. If $n=2$, it is additionally also for $\eta$-symplectic codewords, as well as codewords $\varphi$ with Rad$(\varphi)$ a $2$-dimensional isotropic subspace of $V$.

\subsection{For polar Grassmann code \texorpdfstring{$C_2(V(n,1))$}{}}\label{e=1}\hfill

In this subsection, we first study the weights of indecomposable forms and then state the minimum and second minimum weights of the line polar   Grassmann code for the parabolic case $V\simeq V(n,1)$. In \cite[Remark 3.10]{CG2}, Cardinali and Giuzzi conjectured that for $n\geq3$, the second minimum weight of $C_2(V)$ is $(q^{4n-5}-q^{2n-3})$.  In the following two propositions, we provide a direct proof of their observation for $n\geq 4$ and show that the second minimum weight of $C_2(V)$ for $n=3$ is $(q^7-q^4)< (q^7-q^3)$, which is smaller than the conjectured value.
\begin{prop}\label{e=1_ngeq4}
For $V=V(n,1)$ with $n\geq4$, the weight of an indecomposable codeword %We recall from Lemma  \ref{decomposable} that the minimum weight and second minimum weight among decomposable codewords of  $C_2(V(n,1))$ are $q^{4n-5}-q^{3n-4}$  and $q^{4n-5}-q^{2n-3}$ respectively. We have: \\
is strictly greater than the second minimum weight among decomposable codewords, namely $q^{4n-5}-q^{2n-3}$.
\end{prop}
\begin{proof}
Let $\varphi\in\wedge^2V^*$ be an indecomposable form.  We begin by citing \cite[Equation 9]{Ilaria3} 
    \begin{equation}\label{parabolic}
        \wt(\varphi)=q^{4n-5}-q^{3n-4}+\frac{q^{n-2}}{q^2-1}((q^{n-1}-1)A+B+2C),
    \end{equation}
 where the entries $A, B$ and $C$ are as follows
 \begin{align*}
  A&=q^{2n-2}-1-\#\{u\in \hat{X}_1(V) \colon u \text{ is an eigenvector of } T_{\varphi}\}\\
    B&=\#\{u: u, T_{\varphi}u \in \hat{X}_1(V),  u \text{ is not an eigenvector of }T_{\varphi} \}\\
    C&=\#\{u: u\in \hat{X}_1(V),  u \text{ is not an eigenvector of } T_{\varphi} \text{ and } \eta(T_{\varphi}u) \text{ is a non-square}\}.
   \end{align*}
Adding and subtracting $q^{2n-3}$ in Equation \eqref{parabolic}, we obtain
    \begin{equation}\label{le=1}
       \wt(\varphi)=q^{4n-5}-q^{2n-3}+\frac{q^{n-2}}{q^2-1}((q^{n-1}-1)(A-q^{n-1}(q^2-1))+B+2C). 
    \end{equation}
Since $B, C\geq0$, we set $D=A-q^{n-1}(q^2-1)$. We see that 
\begin{equation}\label{D}
    D=(q^{2n-2}+q^{n-1}-q^{n+1}-1)-\sum_{\lambda\in \Spec(T_{\varphi})}(\#V_{\lambda}-1)-\#(\ker(T_{\varphi}) \cap \hat{X}_1(V).
\end{equation}
We distinguish two cases according to whether $\Rad(\varphi)$ contains non-zero isotropic vectors or not.

\noindent\textbf{Case 1. }Suppose there is a nonzero isotropic vector $u\in \Rad(\varphi)$. Then $X^+\oplus \Span(u)$ is totally isotropic, and the analogous argument for the other sign gives $\dim(X^{\pm})\leq n-1$. Since $r>1$, we obtain
\begin{equation*}
  \begin{split}
      D &\geq q^{2n-2}-q^{2n-2r+1}-2(q^{n-1}-1)-q^{n-1}(q^2-1)\\
    &=q^{n-1}(q^{n-1}-q^{n-2r+2}-q^2-1)+2 \geq q^{n-1}(q^{n-1}-q^{n-2}-q^2-1)+2.
  \end{split}  
\end{equation*}
For $n\geq 4$, the quantity $D>0$ and hence $\wt(\varphi)>(q^{4n-5}- q^{2n-3})$.

\noindent\textbf{Case 2. } Suppose that every nonzero vector in $\Rad(\varphi)$ is anisotropic. Then $n=r$ and consequently,
\begin{equation*}
    \begin{split}
    D&\geq q^{2n-2}-1-2(q^n-1)-q^{n-1}(q^2-1)\\
    &=q^{n-1}(q^{n-1}-q^2-2q+1)+1.
    \end{split}
\end{equation*}
Therefore, for $n\geq 4$, we get $\wt(\varphi)>(q^{4n-5}- q^{2n-3})$.
\end{proof}
\begin{prop}\label{e=1_n=3}
For $V=V(3,1)$, the minimum weight of an indecomposable codeword of $C_2(V)$ is greater than the second minimum weight among decomposable codewords, namely $q^7-q^3$, unless it is an $\eta$-symplectic codeword, in which case its weight is $q^7-q^4$. 
\end{prop}
\begin{proof}
    For $n=3$, we modify Equation \eqref{le=1} by adding and substracting $q^4$ we get,
    \[\wt(\varphi)=q^7-q^4+q(A-q^4+q^3)+\frac{q}{q^2-1}(B+2C).\]
    Since $B, C\geq0$, we look into the quantity $D=A-q^4+q^3$. Substituting the value of $A$ 
    \[D=q^3-1-\sum_{\lambda\in \Spec(T_{\varphi})}(\#V_{\lambda}-1)-\#(\ker(T_{\varphi}) \cap \hat{X}_1(V)) \]

   We distinguish two cases according to whether $\Rad(\varphi)$ contains a nonzero isotropic vector.
   
  \noindent\textbf{Case 1. } Suppose that $\Rad(\varphi)$ contains a nonzero isotropic vector.  If $r=3$, then $\dim(\Rad\varphi)=1$ and the maximum dimension of an eigenspace $V_{\lambda}$ is 2. Consequently,
    \begin{equation*}
    \begin{split}
    D&\geq q^{3}-1-2(q^2-1)-(q-1)\\
    &=(q-2)(q^2-1)>0.
    \end{split}
\end{equation*}
For $r=2$, $\dim(\Rad\varphi)=3$. 
 Then $\Rad(\varphi)$ has following possibilities:
\begin{enumerate}
\item $V(0,2) \oplus_\perp\bF$ (with quadratic form  $x^2-\ep y^2$)
    \item $V(1,0)\oplus_\perp\bF$ (with quadratic form $xy$)
    \item $V(1,1)$ (with quadratic form $xy-z^2$ or $xy-\ep z^2$ ).
    \item $V(0,[1])\oplus_\perp\bF^2$
    \item $V(0,[1^\epsilon])\oplus_\perp\bF^2$
    \item $\bF^3$
\end{enumerate}
Let $s$ be the dimension of a maximal isotropic subspace in $\Rad(\varphi)$. The following table lists the quantity $D$ for each value of $s$:
\begin{table}[H]
\centering
\footnotesize
    \begin{tabular}{c|c|c|c}
    $s$   &  $\#\{\text{eigenvectors of } T_\varphi\}\leq$  & $\#\{\ker(T_{\varphi}) \cap \hat{X}_1(V(n,1))\}\leq$ & $D\geq$ \\           \hline                 
$s=1$ & $2(q^2-1)$ & $q^2-1$ & $q^2(q-3)+2$\\
$s=2$ &  $2(q-1)$ &  $2q^2-q-1$  &  $q(q^2-2q-1)+2$\\
$s=3$ & 0 & $q^3-1$ & 0
 \end{tabular}
 \end{table}
For $s=1,2$, the quantity $D>0$. We see the last case when $D=0$ and $\Rad{\varphi} \simeq \bF^3$. In this case, $W = (\Rad(\varphi))^\perp \simeq \bF^3\oplus [1] $. Since $\Rad(\varphi) \subset T_\varphi(V)$, the $6$-dimensional inverse image $T_\varphi^{-1}(\Rad{\varphi})$ must contain non-zero isotropic vectors disjoint from Rad$(\varphi)$. This shows that $B>0$, and hence 
wt$(\varphi)>(q^7-q^4)$.

%Therefore, $\#(\ker(T_{\varphi}) \cap \hat{X}_1(V(n,1))$ is bounded above by $(q-1)$ if $B|_{\Rad{\varphi}} \simeq V(0,2)+\bF$, by $2q^2-q-1$ if $B|_{\Rad{\varphi}} \simeq V(1,0)+\bF$ and by $(q^2-1)$ if $B|_{\Rad{\varphi}} \simeq V(1,1)$. As the dimension of $\Rad\varphi$ is 3, the number of eigenvalues can be  $l=1,2$. If $l=2$, then 
% \begin{equation*}
 %   \begin{split}
%    D&\geq q^{3}-1-4(q-1)-(2q^2-q-1)\\
%    &=(q-1)(q^2-1)+1>0.
%   \end{split}
%\end{equation*}
\noindent\textbf{Case 2. }Suppose every nonzero vector in $\Rad(\varphi)$ is anisotropic. Since $\Rad(\varphi)$ is either dimension 1 or 3, and we know that every 3-dimensional space always contains a nonzero isotropic vector, hence $\dim(\Rad(\varphi))=1$ and $r=3$. The number of positive eigenvalues can be $l=1,2 \text{ or } 3$. If $l=3$, all six eigenspaces have dimension 1, so 
\[D\geq q^3-1-6(q-1)=q(q^2-6)+5>0.\]

If $l=2$, four eigenspaces have dimension at most $2$. If all $\dim(V_{\pm \lambda_i})=1$, then 

\[D\geq q^3-1-4(q-1)=q(q^2-4)+3>0,\] 

If $\dim(V_{\pm \lambda_i})=2$, then 
\[D\geq q^3-1-2(q^2-1)-2(q-1)=(q-1)(q^2-q-3)>0.\] 
If $l=1$, then two eigenspaces may have dimension at most 3. For $\dim(\pm\lambda)=1,2$, the quantity $D>0$. When $\dim( V_{\pm\lambda})=3$, the subspaces $V_{\pm\lambda}$ are two maximal isotropic spaces in $V(3,1)$, and hence $\varphi$ is $\eta$-symplectic by Lemma \ref{lem_symplectic}, and  $\wt(\varphi)=(q^7-q^4)$  by Lemma \ref{symplecticlemma}.

\end{proof}

\subsubsection{Proof of Theorems \ref{min_dist} and \ref{second_min_wt} for $e=1$} \hfill \\
From \cite{Ilaria3}, for $n\geq2$, the minimum distance of $C_2(V(n,1))$ is $(q^{4n-5}-q^{3n-4})$. For $n>2$, this weight is attained only for hyperbolic codewords, and for $n=2$, it is also attained by $\eta$-symplectic codewords.

By Proposition \ref{e=1_ngeq4}, the second minimum weight of $C_2(V(n,1))$ is $(q^{4n-5}- q^{2n-3})$ when $n \geq 4$ and is attained only for decomposable codewords which are hyperbolic or elliptic. Proposition \ref{e=1_n=3} asserts that for $n=3$, the second minimum weight is $q^7-q^4$, attained only for $\eta$-symplectic codewords.

In \cite[Theorem 2.4]{CG1}, the weight spectrum of $C_2(V(2,1))$ is given and the second minimum weight is $q^3-q$.

\section{The first \texorpdfstring{$(n+e-1)$}{} higher weights of \texorpdfstring{$C_2(V(n,e))$}{}}\label{higher}
In this section, we prove Theorem \ref{higher_wt} on the higher weights of $C_2(V)$. 
\subsection{Proof of Theorem \ref{higher_wt} for \texorpdfstring{$e=1$}{}} \label{re=1} \hfill \\
    For $C = C_2(V(n,1))$, we need to show that the first $n+e-1=n$ generalized higher weights  are \[ d_r(C)= (q^{3n-4}+q^{3n-5} + \dots +q^{3n-3-r}) (q^{n-1}-1), \quad 1 \leq r \leq n.\]
    Let $D$ be the $r$-dimensional subcode of $C$ given by
    \[ D= b^{2n+1} \wedge \text{Span}\{ b^1, \dots, b^{2r-1}\}, \quad 1 \leq r \leq n.\] Each codeword of $D$ is $1$-decomposable and hence   a minimum distance codeword. Therefore, by part (1) of Lemma \ref{Griesmer_realize}, we get:
\[\text{wt}(D)= d_r(C) =  d_1(1+q^{-1} + \dots+ q^{-(r-1)}).\]
Using the value $d(C)=q^{3n-4}(q^{n-1}-1)$, we can write this as 
\[ d_r(C)= (q^{3n-4}+q^{3n-5} + \dots +q^{3n-3-r}) (q^{n-1}-1), \quad 1 \leq r \leq n.\]\qed

\subsection{Proof of Theorem \ref{higher_wt} for \texorpdfstring{$e=0$}{}} \label{re=0} \hfill \\
    For $C=C_2(V(n,0))$, we need to show that the first $n+e-1=n-1$ generalized higher weights $d_r(C)$ for $1 \leq r \leq n-1$ are
    \begin{enumerate}
        \item in case $n \geq 4$ are:  $(q^{4n-7}+q^{4n-8} + \dots +q^{4n-r-6})$
        \item  in case $n=3$ are: $d_1(C)=q^5-q^2$ and 
        \[ d_2(C)= d_1 \left( 1 + \frac{q^{-1}}{1-q^{-3}} \right)\]
        \item in case $n=2$ is: $d_1=q^3-q^2$. 
    \end{enumerate}
   For $n \geq 4$, let $D$ be the $r$-dimensional subcode given by 
   \[ D=  b^1 \wedge \text{Span}\{b^3, \dots, b^{2r+1}\}, \quad 1 \leq r \leq n-1. \]
  Each codeword of $D$ is isotropic and hence a minimum distance codeword. Therefore, by part (1) of  Lemma \ref{Griesmer_realize}, we get:
\[\text{wt}(D)= d_r(C) =  d_1(1+q^{-1} + \dots+ q^{-(r-1)}).\]
For $n=2$, we have $n+e-1=1$, and hence only $d_1(C)$ is being asserted.\\
For $n=3$, we need the following lemma:
\begin{lem}
For $n=3$, there is no line of $\bP(\wedge^2V^*)$ contained in the locus of minimum distance codewords, i.e.   $\eta$-symplectic codewords.     \end{lem}
\begin{proof}
    Suppose $L=\varphi_0 + x \varphi_1$ for $x \in \bF_q \cup \infty$, is a line of $\bP(\wedge^2 V^*)$  contained in the locus of $\eta$-symplectic codewords. We may assume $\varphi_1=b^1\wedge b^2+ b^3\wedge b^4+b^5 \wedge b^6$.  Let  $T_x=T_{\varphi_0} + x T_{\varphi_1}$ be the corresponding family of linear maps. By Definition \ref{symplectic}, there is a pair of complementary maximal isotropic spaces $(W^+_x, W^-_x)$ and a function $\lambda(x)$ with the property that $T_x$ acts as $\lambda(x)$ on $W^+(x)$ and as 
    $-\lambda(x)$ on $W^-(x)$. For $x=\infty$, we have $\lambda(\infty)=1$ and $W^+(\infty)=\text{Span}\{b_1, b_3, b_5\}$, 
$W^-(\infty)=\text{Span}\{b_2, b_4, b_6\}$.
It follows that 
\[\lambda(x)^2 \, I_6 = T(x)^2= (\lambda(0)^2+ x^2) I_6 + x  \,(T_{\varphi_0} T_{\varphi_1} + T_{\varphi_1} T_{\varphi_0}),\]
where $I_6$ denotes the identity linear transformation on $V$.
This forces $(T_{\varphi_0} T_{\varphi_1} + T_{\varphi_1} T_{\varphi_0}) = a I_6$ for some $a \in \bF_q$. We now get 
\[ (x +a/2)^2  -(a^2/4- \lambda(0)^2) =\lambda(x)^2\]
Since $\lambda(x) \neq 0$, the quadratic polynomial $g(X)=(X +a/2)^2  -(a^2/4- \lambda(0)^2)$ is irreducible. However,  for an irreducible quadratic polynomial $g(X)$, there are $(q+1)/2$ values of $x \in \bF_q$ for which $g(x)$ is a non-square, contradicting the fact that $g(x)=\lambda(x)^2$ is  a non-zero square for all $x \in \bF_q$. This contradiction shows that the hypothesis that the line $L$ is contained in the locus of $\eta$-symplectic codewords is false.

% Since $T_{\varphi_1}^2=I_6$, we may write this as   
% \[ (T_{\varphi_0}-a/2  \, T_{\varphi_1})T_{\varphi_1} + T_{\varphi_1} (T_{\varphi_0}-a/2 \,  T_{\varphi_1})=0.\] Thus, replacing $\varphi_0$ with $\varphi_0 -a/2 \varphi_1$, we may without loss of generality assume that 
% \[ T_{\varphi_0} T_{\varphi_1}=- T_{\varphi_1} T_{\varphi_0}.\]
% For $u \in W^\infty_+$, let
% $T_{\varphi_0} u  =v_+ + v_-$ with respect to the decomposition $V = W_\infty^+ \oplus W_\infty^-$.  we have 
% \[
% v_+ + v_-= T_{\varphi_0} u=T_{\varphi_0} T_{\varphi_1} u
% = - T_{\varphi_1} T_{\varphi_0} u=- T_{\varphi_1}(v_+ + v_-)= -v_+ + v_-, \]
% which shows that $v_+=0$, i.e. $T_{\varphi_0}(W_\infty^+) \subset W_\infty^-$. Since dim$(W_\infty^+)=3$ is odd, the restriction of the alternating form $\varphi_0$ to $W_\infty^+$ has a non-trivial radical. Let $u \in W_\infty^+$ be such that $\varphi_0(u, W_\infty^+)=B(T_{\varphi_0} u, W_\infty^+)=0$. Using the fact that $T_{\varphi_0} u$ lies in the isotropic subspace  $ W_\infty^-$, we get $B(T_{\varphi_0} u,W_\infty^-)=0$. Thus,  
% $B(T_{\varphi_0} u,V)=0$ contradicting the fact that the bilinear form $B$ is non-degenerate. This contradiction shows that the hypothesis that the line $L$ is contained in the locus of $\eta$-symplectic codewords is false.
\end{proof}

Consider the two-dimensional subcode $D$ of $C$ corresponding to the line $L$ of $\bP(\wedge^2 V^*)$ given by $\varphi_x=(b^1 \wedge (b^2+x b^3)+ b^3 \wedge (b^4-x b^1) +b^5 \wedge b^6)$ for $x \in \bF_q \cup \infty$. We note that $\varphi_x$ equals the isotropic codeword $b^1 \wedge b^3$  for $x= \infty$.  For $x \in \bF_q$, we claim $\varphi_x$  is $\eta$-symplectic: indeed for the corresponding linear map $T_{\varphi_x}$, the pair of complementary maximal  isotropic subspaces spanned by $\{b_1+x b_4, b_3- x b_2, b_5\}$ and $\{b_2, b_4, b_6\}$ are eigenspaces for the eigenvalues $1$ and $-1$ respectively. Since  isotropic codewords  realize the second minimum weight $d'(C)=q^5$,  and $\eta$-symplectic codewords realize the minimum distance $d(C)=(q^5-q^2)$, we get from  \eqref{eq:wt_subcode} that 
\[\text{wt}(D)=  d(C) +d'(C)/q.\]
It now follows from part (2) of Lemma \ref{Griesmer_realize} that 
\[ d_2(C) =  d(C) +  d'(C)/q= q^5-q^2+q^4=d(C)(1+ \tfrac{q^{-1}}{1-q^{-3}}).\]

\subsection{Proof of Theorem \ref{higher_wt} for \texorpdfstring{$e=2$}{}} \label{re=2} \hfill \\
For $C=C_2(V(n,2))$, we need to show that the first $n+e-1=n+1$ generalized higher weights are: 
\[d_r(C)=(q^{n}+q^{n-1} + \dots +q^{n+1-r}-1) (q^{n-1}-1)q^{2n-2}, \quad  1 \leq r \leq n+1. \]
We need the following elementary lemma:
\begin{lem}
There is no line of $\bP(\wedge^2 V^*)$ contained in the locus of elliptic decomposable codewords.    
\end{lem}
\begin{proof} Suppose there is such a line. Taking $\sharp$, we get a line $L$ contained in $G_2(V)$, such that each of the $(1+q)$ points of $L$ represent elliptic $2$-dimensional subspaces of $V$. Let us denote these subspaces by $\{U_x \colon x \in \bF_q \cup \infty\}$. It is well-known that for a line $L$ to be contained in $G_2(V)$, there is a one-dimensional subspace $\bF_q u$ of $V$ common to all of $U_x$. The quotient space $(V_u, \bar \eta) = V/(\bF_q u)$ is parabolic of type $V(n,[1^\ep])$ or $V(n,[1])$ according as $-\eta(u)$ is a square or non-square. Consider the line
$\bar L$ of $\bP(V_u)$ given by $U_x/(\bF_q u)$ for  $x \in \bF_q \cup \infty$. Each of the $(1+q)$ one-dimensional subspaces $U_x/(\bF_q u)$ of $V_u$ are of type $[1^\ep]$ or $[1]$, again according as $-\eta(u)$ is a square or non-square. Let $W$ be the two-dimensional subspace of $V_u$ given by $\bP(W)=\bar L$. Since $\bar \eta(w) \neq 0$ for $w \in \bP(W)$, we see that $W$ must be an elliptic subspace of $V_u$ and hence exactly $(1+q)/2$ points of $\bar L$ are of type $[1]$ and $[1^\ep]$ each, contradicting the fact that  the $(q+1)$ points of $\bar L$ are all of type $[1]$ or all of type $[1^\ep]$.
\end{proof}
Let $D$ be the  $r$-dimensional subcode of $C$ given by
\[ D=\{ b^{2n+2} \wedge \theta \colon \theta \in \text{Span}\{b^{2n+1}, b^1, b^3, \dots, b^{2r-3}\} \}.\]
The $(r-1)$-dimensional subcode of $D$
given  by $b^{2n+2} \wedge \text{Span}\{b^1,b^3,\dots, b^{2r-3}\}$ consists of $1$-decomposable codewords which realize the second minimum distance $d'(C)=(q^{4n-3} - q^{3n-2})$, and the remaining $q^{r-1}$ elements of $\bP(D)$ given by 
\[ \{ b^{2n+2} \wedge (b^{2n+1}+\theta) \colon \theta \in \text{Span}\{b^1, b^3,\dots,b^{2r-3}\}\},\] are elliptic codewords realizing the minimum distance $d(C)=q^{(4n-3)}\, (1-q^{-(n-1)}) (1-q^{-n})$. Using \eqref{eq:wt_subcode}, we get 
\[\text{wt}(D)=  d(C) +d'(C) (1/q+ \dots+1/q^{r-1}),\]
and hence $d_r(C)=d(C) +d'(C) (1/q+ \dots+1/q^{r-1})$ by Part (2) of Lemma \ref{Griesmer_realize}. Using the values of $d(C)=q^{(4n-3)}\, (1-q^{-(n-1)}) (1-q^{-n})$ and $d'(C)=(q^{4n-3} - q^{3n-2})$, we can write
    \[ d_r(C)= (q^{n}+q^{n-1} + \dots +q^{n+1-r}-1) (q^{n-1}-1)q^{2n-2}, \quad  1 \leq r \leq n+1. \]
% For $n=2$,  the minimum weight is $q^3-q^2$ as in \cite[Main Theorem]{Ilaria3}.
\qed

%\subsection{Proof of Theorem \ref{higher_wt}} \hfill \\ The theorem follows directly from Propositions \ref{re=1},\ref{re=0},\ref{re=2}.
\section*{Acknowledgment}

The second author was supported by UAEU (Grant G00005533). She thanks IISER Pune, where this work was carried out.

%\bibliography{refs_OG}

\begin{thebibliography}{10}
\bibitem{CG1}
I.~Cardinali and L.~Giuzzi, \emph{Codes and caps from orthogonal {G}rassmannians}, Finite Fields Appl. \textbf{24} (2013), 148--169.

\bibitem{Ilaria3}
I.~Cardinali, L.~Giuzzi, K.V. Kaipa, and A.~Pasini, \emph{Line polar {G}rassmann codes of orthogonal type}, J. Pure Appl. Algebra \textbf{220} (2016), no.~5, 1924--1934.

\bibitem{CG2}
I.\vspace{0mm} Cardinali and L.~Giuzzi, \emph{Minimum distance of orthogonal line{-G}rassmann codes in even characteristic}, J. Pure Appl. Algebra (2018), no.~10, 2975--2988.

\bibitem{GL}
S.~R. Ghorpade and G.~Lachaud, \emph{Higher weights of {G}rassmann codes}, Coding theory, Cryptography and Related areas ({G}uanajuato, 1998), Springer, Berlin, 2000, pp.~122--131.

\bibitem{GPP}
S.~R. Ghorpade, A.~R. Patil, and H.~K. Pillai, \emph{Decomposable subspaces, linear sections of {G}rassmann varieties, and higher weights of {G}rassmann codes}, Finite Fields Appl. \textbf{15} (2009), no.~1, 54--68.

\bibitem{GhorpadeKaipa}
S.R. Ghorpade and K.V. Kaipa, \emph{Automorphism groups of {G}rassmann codes}, Finite Fields and Their Applications \textbf{23} (2013), 80--102.

\bibitem{Grove}
L.C. Grove, \emph{Classical groups and geometric algebra}, Graduate Studies in Mathematics, vol.~39, American Mathematical Society, Providence, RI, 2002.

\bibitem{Hirschfeld_book}
J.~W.~P. Hirschfeld, \emph{Projective geometries over finite fields}, The Clarendon Press, Oxford University Press, New York, 1979, Oxford Mathematical Monographs.

\bibitem{Hirschfeld4}
J.~W.~P. Hirschfeld and J.~A. Thas, \emph{General {G}alois geometries}, Springer Monographs in Mathematics, Springer, London, 2016.

\bibitem{KP}
K.V. Kaipa and H.K. Pillai, \emph{Weight spectrum of codes associated with the {G}rassmannian {$G(3,7)$}}, IEEE Trans. Inform. Theory \textbf{59} (2013), no.~2, 986--993.

\bibitem{Nogin1}
D.~Yu. Nogin, \emph{Codes associated to {G}rassmannians}, Arithmetic, geometry and coding theory ({L}uminy, 1993), de Gruyter, Berlin, 1996, pp.~145--154.

\bibitem{Nogin2}
D.~Yu. Nogin, \emph{The spectrum of codes associated with the {G}rassmannian variety {$G(3,6)$}}, Problems of Information Transmission \textbf{33} (1997), no.~2, 114--123.

\bibitem{Ryan1}
C.T. Ryan, \emph{An application of {G}rassmannian varieties to coding theory}, Congr. {N}umer. \textbf{57} (1987), 257--271.

\bibitem{Tsfasman}
M.~Tsfasman, S.~Vl{\u{a}}du{\c{t}}, and D.~Nogin, \emph{Algebraic geometric codes: basic notions}, Mathematical Surveys and Monographs, vol. 139, American Mathematical Society, Providence, RI, 2007.

\bibitem{Wei}
V.K. Wei, \emph{Generalized {H}amming weights for linear codes}, IEEE Transactions on Information Theory \textbf{37} (1991), no.~5, 1412--1418.

\end{thebibliography}

\bibliographystyle{amsplain}

\end{document}